\documentclass[reqno]{amsart}
\newenvironment{nouppercase}{
  
  \renewcommand{\uppercasenonmath}[1]{}}{}
\usepackage{graphicx}
\usepackage{amsmath}
\usepackage{amssymb}
\usepackage{amsthm}
\usepackage{mathrsfs}
\usepackage{fullpage}
\usepackage{hyperref}
\usepackage{cite}
\usepackage{url}
\usepackage{appendix}
\usepackage{algorithm}
\usepackage{algpseudocode}
\usepackage{multirow}
\usepackage[table,xcdraw]{xcolor}
\usepackage{arydshln}
\usepackage{float}
\usepackage{enumerate}
\usepackage{tabularx}
\usepackage{enumitem}
\setlist[enumerate,1]{label=(\alph*)}
\setlist[enumerate,2]{label=(\arabic*)}
\title{On Integers Not Representable as $\pm p\pm a^k$ or $\pm p\pm a^k\pm a^\ell$}
\date{}
\thanks{The original manuscript was completed in late 2025 and subsequently submitted for journal publication. Following a period of peer review, it is now being made publicly available for the first time as a preprint.}

\author{Yuda Chen}
\address{School of Mathematical Sciences and LPMC, Nankai University, Tianjin 300071, China}
\email{Yuda Chen: math.yuda.chen@gmail.com}
\author{Huixi Li}
\address{School of Mathematical Sciences and LPMC, Nankai University, Tianjin 300071, China}
\email{Huixi Li: lihuixi@nankai.edu.cn}
\author{Shengxuan Tang}
\address{School of Mathematical Sciences and LPMC, Nankai University, Tianjin 300071, China}
\email{Shengxuan Tang: shengxuantang@mail.nankai.edu.cn}
\author{Weiyi Wang}
\address{School of Mathematical Sciences and LPMC, Nankai University, Tianjin 300071, China}
\email{Weiyi Wang: weiyiwang@mail.nankai.edu.cn}
\author{Yifei Wang}
\address{School of Mathematical Sciences and LPMC, Nankai University, Tianjin 300071, China}
\email{Yifei Wang: mathwangyifei@mail.nankai.edu.cn}

\newtheorem{theorem}{Theorem}[section]
\newtheorem{proposition}{Proposition}[subsection]
\newtheorem{lemma}[theorem]{Lemma}
\newtheorem{corollary}[theorem]{Corollary}

\theoremstyle{definition}
\newtheorem{definition}{Definition}
\allowdisplaybreaks

\begin{document}

\begin{abstract}
In 1950, Erd\H{o}s introduced the tool of covering systems to prove there exists an arithmetic progression in the set of odd numbers not representable as $p + 2^k$. In 2010, Sun proved all such arithmetic progressions can be obtained from covering systems. 
The ternary case was studied by Crocker in 1971, who proved there are infinitely many odd numbers not representable as $p+2^m+2^n$. In this paper we introduce the tool of double covering systems, and more generally $k$-tuple covering systems, to study arithmetic progressions having zero-density intersections with the sets of numbers representable as $\pm p\pm a^k$ or $\pm p\pm a^k\pm a^\ell$ for general values of $a \geq 2$ and certain positive integers $k$ and $\ell$. 
\end{abstract}

\begin{nouppercase}
\maketitle
\end{nouppercase}

\section{Introduction}

In 1849, De Polignac \cite{dePolignac1849} conjectured that every odd number larger than $3$ is representable as $p+2^k$, where $p$ is an odd prime and $k \geq 1$. Soon he realized there are many counterexamples to this conjecture, such as $127$ and $959$ \cite{Euler}. In 1950, van der Corput \cite{vanderCorput1950} proved such numbers have a positive lower density, follow up works include \cite{Erdos1950, HabsiegerRoblot2006, Chen2024, CDL2025}. Earlier in 1934, Romanoff \cite{Romanoff1934} proved numbers representable as $p + a^k$, where $a \geq 2$, possess a positive lower asymptotic density, follow up works include \cite{Sun2004NJ, Lv2007, HabsiegerRoblot2006, Pintz2006, Sun2010, HS2010, ES2018}. In 2020, del Corso et al. \cite{DDDR2020} estimated that the positive odd integers not representable as $p + 2^k$ have asymptotic density approximately $6.3 \%$ within the positive integers, extending a previous result by Romani \cite{Romani1978, Romani1983}.

Let $\mathcal{U}$ be the set of positive odd integers that cannot be represented as $p + 2^k$. Erd\H{o}s' work \cite{Erdos1950} in 1950 was remarkably elegant, innovative, and inspiring, opening up new avenues of research. He introduced the tool called covering system and proved the set $\mathcal{U}$ contains the infinite arithmetic progression $\{11184810 h+7629217\}_{h=1}^{\infty}$. A covering system of the integers is a collection of residue classes whose union is $\mathbb{Z}$. Erd\H{o}s used the covering system $\{0 \pmod{2}, 0 \pmod{3}, 1 \pmod{4}, 3 \pmod{8}, 7 \pmod{12}, 23 \pmod{24} \}$ to cover the exponent $k$ and applied the Chinese Remainder Theorem to obtain his arithmetic progression. His idea was further developed by Sun \cite{Sun2010}, who proved in 2010 all such arithmetic progressions correspond to covering systems. 

Erd\H{o}s \cite{Erdos1995, Bloom} conjectured in 1995 that $\mathcal{U}$ is the union of an infinite arithmetic progression and a set of asymptotic density zero. Chen \cite{Chen2023} disproved this conjecture by proving the stronger result that, for any finite union $A$ of infinite arithmetic progressions contained in $\mathcal{U}$, the set $\mathcal{U}\setminus A$ contains an infinite arithmetic progression. In 2025, Chen, Dai, and Li \cite{CDL2025} proved by a computational approach that $11184810$ is the least possible common difference of an infinite arithmetic progression contained in $\mathcal{U}$, and determined the $48$ admissible residue classes modulo $11184810$. Chen \cite{Chen2024} gave a different proof of the lower bound and proved that the common difference $M$ of any such progression satisfies $\omega(M)\geq7$, with equality if and only if $\operatorname{rad}(M)=11184810$. Here $\omega(M)$ denotes the number of distinct prime divisors of $M$, and $\operatorname{rad}(M)$ is their product.

Variants of the problem have been considered by many mathematicians. In 1975, Cohen and Selfridge \cite{CS1975} found an arithmetic progression of odd numbers not containing $p^\alpha+2^k$ and $\pm(p^\alpha-2^k)$, whose modulus is a $94$-digit number. Sun \cite{Sun2000} found another arithmetic progression with smaller common difference with $29$ digits in 2000. 

In 2004, Sun \cite{Sun2004YZ} found an even arithmetic progression whose common difference has $14$ prime factors, not containing number of the form $p+3^k$. 

For numbers not representable as the sum of a prime and two powers, in 1971, Crocker \cite{Crocker1971} proved that there are infinitely many positive odd numbers which cannot be represented as $p + 2^m + 2^n$, where $p$ is a prime and $m, n$ are positive integers. 
In 2011, Pan \cite{Pan2011} improved this result considerably. He proved the number of such numbers up to $x$ is $\gg x \exp\left( -C \log x \cdot \frac{\log \log \log \log x}{\log \log \log x} \right)$ where $C$ is an absolute constant. Ding, Sun and Zhao \cite{DSZ2026} also improved this lower bound. 
In 2008, Chen, Feng and Templier \cite{CFT2008} studied numbers not representable as $p + k^a + k^b$, where $k$ is an odd positive integer not of the form $2^m - 1$, where $m \geq 1$. 
In 2022, Ding \cite{Ding2022} solved a problem by Yang and Chen \cite{YC2014} and proved that the set of positive integers that can be represented as the sum of $p + 2^{k} + 2^{\ell}$, where $p$ is a prime, $k$ and $\ell$ are square numbers, has a positive lower asymptotic density. 
In 2025, Xu and Chen \cite{CX2025} improved Ding's result. Xu and Chen \cite{XC2026} subsequently proved that an arithmetic progression of odd positive integers containing no number of the form $p+2^{k^2}+2^{\ell^2}$ has common difference at least $510$ and at least four distinct prime factors, with both bounds sharp. 
In 2024, Chen and Xu\cite{CX2024} proved that, for positive real numbers $r_1$, $\dots$, $r_t$, the set $R_2(r_1,r_2,\dots,r_t)=\{p + 2^{ \lfloor k_1^{r_1} \rfloor} + \dots + 2^{\lfloor k_t^{r_t} \rfloor}\mid p\text{ is prime and }k_1,k_2,\dots,k_t\in\mathbb Z^+\}$ has a positive lower asymptotic density provided $\sum_{i=1}^tr^{-1}_i\geq1$ and at least one of $r_1, \dots, r_t$ is an integer. 
Ding and Zhai \cite{DZ2025} removed the unnecessary condition ``at least one of $r_1, \dots, r_t$ is an integer".

We consider the generalization of the aforementioned results by replacing $2$ with an arbitrary positive integer $a \geq 2$. In this paper, for any given $a \geq 2$, we construct specific arithmetic progressions $\{x+M\cdot h\}_{h=1}^{\infty}$ such that their intersection with the sets 
\[
\begin{aligned}
    U_a = \{ p + a^k \mid p \text{ is a prime number}, k \in \mathbb{Z}^+ \}\\ V_a=\{ p - a^k \mid p \text{ is a prime number}, k \in \mathbb{Z}^+ \}
\end{aligned}
\] 
has zero asymptotic density. Furthermore, we will study $\{x+M\cdot h\}_{h=1}^{\infty}$ whose intersection with 
\[
\begin{aligned}
    \Upsilon_a = \{ p + a^k + a^\ell \mid p \text{ is a prime number}, k,\ell \in \mathbb{Z}^+ \}\\
    \Psi_a = \{ p - a^k - a^\ell \mid p \text{ is a prime number}, k,\ell \in \mathbb{Z}^+ \}\\
    \Omega_a = \{ p + a^k - a^\ell \mid p \text{ is a prime number}, k,\ell \in \mathbb{Z}^+ \}
\end{aligned}
\]
has zero asymptotic density. Throughout, the common difference $M>2$ of an arithmetic progression is assumed to be a positive even square-free integer, and we assume
$(M,a)=\begin{cases}
    1,&\text{if }2\nmid a\\
    2,& \text{if }2\mid a.
\end{cases}$
The minima and classifications of common differences below concern the existence of an initial value $x$ in the indicated parity class for which the required intersection has asymptotic density zero.

For a sumset $U$ consisting of numbers of the form $p+f(a)$, we denote by $\overline{U}$ the sumset consisting of numbers of the form $-p+f(a)$. 
So here $\overline{U_a}=\{ -p + a^k \mid p \text{ is a prime number}, k \in \mathbb{Z}^+ \}$, etc. 
We will show that, when $x$ and $a$ have different parity, $\{x+M\cdot h\}_{h=1}^{\infty}\cap U_a$ has asymptotic density zero if and only if $\{x+M\cdot h\}_{h=1}^{\infty}\cap (U_a\cup\overline{U_a})$ has asymptotic density zero.
Analogous conclusions hold for $V_a,\Upsilon_a,\Psi_a$ and $\Omega_a$ in their corresponding parity classes; see Proposition~\ref{+-prime-equivalence}. 
After that we prove the first main theorem of this paper, which is stated as follows. 

\begin{theorem}\label{p+a^k}
Let $a \geq 2$ be an integer. 
\begin{enumerate}
    \item\label{even} For $a=2$, there exists an arithmetic sequence of odd numbers\ $\{x+M\cdot h\}_{h=1}^{\infty}$ such that\ $\{x+M\cdot h\}_{h=1}^{\infty}\cap (U_a\cup \overline{U_a})$ has zero asymptotic density and $\min\omega(M)=7$. In particular, we have $\omega(M)=7$ if and only if $M=11184810$. 
    \item\label{composite} Let $a$ be an odd number and $a-1$ is not a power of $2$, or let $a$ be an even number other than $2$. Then there exists an arithmetic sequence \ $\{x+M\cdot h\}_{h=1}^{\infty}$ such that $a,x$ have different parity and $\{x+M\cdot h\}_{h=1}^{\infty}\cap (U_a\cup \overline{U_a})$ has zero asymptotic density and $\min\omega(M)=2$. In particular, we have $\omega(M)=2$ if and only if $M=2q$ and
    \[
    x\equiv\begin{cases}q+1\pmod{2q},&\text{if }a\text{ is odd},\\1\pmod{2q},&\text{if }a\text{ is even},\end{cases}
    \]
    where $q$ is an odd prime factor of $a-1$.
    \item\label{prime} Let $a=2^m+1$ for some positive integer $m$.
    \begin{enumerate}
        \item\label{prime1} If $\frac{a+1}{2}=2^{m-1}+1$ is composite but $m\neq4$, there exists an arithmetic sequence of even numbers\ $\{x+M\cdot h\}_{h=1}^{\infty}$ such that $\{x+M\cdot h\}_{h=1}^{\infty}\cap (U_a\cup \overline{U_a})$ has zero asymptotic density and $\min\omega(M)=3$. In particular, we have $\omega(M)=3$ if and only if $M=2p_1p_2$, where $p_1$ and $p_2$ are two distinct odd prime factors of $a+1$.
        \item\label{prime2} If $\frac{a+1}{2}=2^{m-1}+1$ is a prime number or a proper prime power, then $m=1$, $m=4$, or $m-1$ is a power of $2$. There exists an arithmetic sequence of even numbers\ $\{x+M\cdot h\}_{h=1}^{\infty}$ such that\ $\{x+M\cdot h\}_{h=1}^{\infty}\cap (U_a\cup \overline{U_a})$ has zero asymptotic density with $$\min\omega(M)\begin{cases}
            =4,&\text{if }m=4,5,9,17,\\
            =5,&\text{if }m=3,\\
            =6,&\text{if }m=2,\\
            =10,&\text{if }m=1,\\
            \in\{4,5,6\},&\text{for other }m\text{ such that }2^{m-1}+1\text{ is a Fermat prime,}
        \end{cases}$$ and $$\begin{cases}
            m=4, \omega(M)=4,&\text{if and only if }M=870,\\
            m=5, \omega(M)=4,&\text{if and only if }M=18530,\\
            m=9, \omega(M)=4,&\text{if and only if }M\in\{67634690, 527366\},\\
            m=17, \omega(M)=4,&\text{if and only if }M\in\{260181890, 2836106465930,\\& 225186853394842, 333374, 121415282, 1808448674, 1108404026\},\\
            m=3, \omega(M)=5,&\text{if and only if }M\in\{66430,1345210\},\\
            m=2, \omega(M)=6,&\text{if and only if }M\in\{4768371582,10172526\},\\
            m=1, \omega(M)=10,&\text{if and only if }M\in\{65145239332810,9393800553631130\}.\\
        \end{cases}$$
    \end{enumerate}
\end{enumerate}
\end{theorem}
For $a=2$, Chen \cite{Chen2024} proved the corresponding minimum for arithmetic progressions contained entirely in $\mathcal{U}$.
For part \ref{prime}\ref{prime2} of the theorem, we know $2^{m-1}+1$ is a proper prime power if and only if $m=4$ by Lemma \ref{Catalan}.

Results related to $V_a$ are completely identical to those in Theorem \ref{p+a^k}.
And for $U_a\cup V_a$, we have the following conclusion, which is the second main result of our paper.
We denote the number of primitive odd prime factors of $a^n-1$ by $\pi_a(n)$. 
\begin{theorem}\label{p+-a^k}
We can divide $a\ge2$ into three categories.
\begin{enumerate}
    \item\label{+-trivial} Let $a$ satisfy that $a-1$ is not a power of $2$, including $2^0$. Then there exists an arithmetic sequence $\{x+M\cdot h\}_{h=1}^{\infty}$ such that $a,x$ have different parity and $\{x+M\cdot h\}_{h=1}^{\infty}\cap \left((U_a\cup V_a)\cup \overline{(U_a\cup V_a)}\right)$ has zero asymptotic density and $$\min\omega(M)\begin{cases}
        =3,&\text{if }\pi_a(1)\ge2,\\
        \le7,&\text{if }\pi_a(1)=1 \text{ and }a+1\text{ is not power of $2$},\\
        \le13,&\text{if }\pi_a(1)=1 \text{ and }a+1\text{ is  power of $2$}.
    \end{cases}$$
    \item\label{+-normal} Let $a=2^m+1$ such that $\pi_a(2)\ge2$. Then there exists an arithmetic sequence of even numbers $\{x+M\cdot h\}_{h=1}^{\infty}$ such that $\{x+M\cdot h\}_{h=1}^{\infty}\cap \left((U_a\cup V_a)\cup \overline{(U_a\cup V_a)}\right)$ has zero asymptotic density and $$\min\omega(M)=3.$$
    \item\label{+-complex} Let $a=2^m+1$ such that $\pi_a(2)\le1$. There exists an arithmetic sequence $\{x+M\cdot h\}_{h=1}^{\infty}$ such that $a,x$ have different parity and $\{x+M\cdot h\}_{h=1}^{\infty}\cap \left((U_a\cup V_a)\cup \overline{(U_a\cup V_a)}\right)$ has zero asymptotic density and $$\min\omega(M)\le\begin{cases}
        19,&\text{if }m=0,\\
        74,&\text{if }m=1,\\
        13,&\text{if }m=2,\\
        8,&\text{if }m=3,\\
        7,&\text{if }m=4,\\
        7,&\text{if }m=5,\\
        7,&\text{if }m=9,\\
        7,&\text{if }m=17,\\
        1722,&\text{for other }m\text{ such that }2^{m-1}+1\text{ is a Fermat prime}. 
    \end{cases}$$
\end{enumerate}
\end{theorem}
Regarding $\Upsilon_a,\Psi_a,\Omega_a$, we can only solve most cases but not all. For the typical cases, we have the following conclusion, which is the third main result of our paper. 
\begin{theorem}\label{p+a^k+a^l}
Let $a \geq 2$ be an integer. 
\begin{enumerate}
    \item\label{+trivial+} Let $a$ satisfy that $a-1$ is not a power of $2$, including $2^0$. Then there exists an arithmetic sequence of odd numbers \ $\{x+M\cdot h\}_{h=1}^{\infty}$ such that $\{x+M\cdot h\}_{h=1}^{\infty}\cap (\Upsilon_a\cup\overline{\Upsilon_a})$ has zero asymptotic density and $\min\omega(M)=2$. The common differences attaining this minimum for some odd $x$ are exactly $M=2q$, where $q$ is an odd prime factor of $a-1$.
    \item\label{+normal+} Let $a=2^m+1$ satisfy that $\pi_a(2)\ge3$. Then there exists an arithmetic sequence of odd numbers $\{x+M\cdot h\}_{h=1}^{\infty}$ such that $\{x+M\cdot h\}_{h=1}^{\infty}\cap (\Upsilon_a\cup\overline{\Upsilon_a})$ has zero asymptotic density and $\min\omega(M)=4$. 
\end{enumerate}
\end{theorem}
We remark that the above theorem also holds if we replace $\Upsilon_a$ by $\Psi_a$ or $\Omega_a$. We have also considered $\Upsilon_a\cup\Psi_a,\Psi_a\cup\Omega_a,\Omega_a\cup\Upsilon_a$ and $\Upsilon_a\cup\Psi_a\cup\Omega_a$. We will discuss the corresponding conclusions in Section~\ref{p+-union}. 

If we assume $k$ and $\ell$ are square numbers, we can find the arithmetic progressions in which numbers representable as $p + a^k + a^\ell$ have zero asymptotic density. Let $\mathbb{S}$ denote the set of positive square numbers and let 
\[
\begin{aligned}
    \Upsilon_a^\square = \{ p + a^k + a^\ell \mid p \text{ is a prime number}, k,\ell \in \mathbb S \}.\\
    \Psi_a^\square = \{ p - a^k - a^\ell \mid p \text{ is a prime number}, k,\ell \in \mathbb S \}.\\
    \Omega_a^\square = \{ p + a^k - a^\ell \mid p \text{ is a prime number}, k,\ell \in \mathbb S \}.
\end{aligned}
\]
The following theorem is the fourth main theorem of our paper. 
\begin{theorem}\label{p+squarepowers} Let $a\ge 2$ be an integer.
    \begin{enumerate}
    \item\label{sq++} Suppose $\pi_a(1)=0$. Then there exists an arithmetic sequence of odd numbers $\{x+M\cdot h\}_{h=1}^{\infty}$ such that $\{x+M\cdot h\}_{h=1}^{\infty}\cap (\Upsilon_a^\square\cup\overline{\Upsilon_a^\square})$ has zero asymptotic density and 
    \[
    \min\omega(M)\le\begin{cases}
        4,&\text{if }a\neq3,\\
        6,&\text{if }a=3.
    \end{cases}
    \]
    If we replace $\Upsilon_a^\square$ with $\Psi_a^\square$, the conclusion above is also true.
    \item\label{sq+-} Suppose $\pi_a(1)=0$. Then there exists an arithmetic sequence of odd numbers $\{x+M\cdot h\}_{h=1}^{\infty}$ such that $\{x+M\cdot h\}_{h=1}^{\infty}\cap (\Omega_a^\square\cup\overline{\Omega_a^\square})$ has zero asymptotic density and 
    \[
    \min\omega(M)\le\begin{cases}
    4,&\text{if }\pi_a(2)\ge3,\\
        6,&\text{if }a\neq2,3\text{ and }\pi_a(2)=1,2,\\
        7,&\text{if }a=2,\\
        9,&\text{if }a=3.
    \end{cases}
    \]
\end{enumerate}
\end{theorem}

To show our result clearly, here is an example of special case in Theorem \ref{p+a^k+a^l}\ref{+normal+}.

\noindent\textbf{Example.} In the arithmetic progression $\{32770h+1245\}_{h=1}^\infty$, the asymptotic density of terms that can be represented as $p+32769^{k}+32769^{\ell}$ is zero. (Here $32769=2^{15}+1$.) 

The following array shows the construction with a double covering system. The specific explanation can be found in Section~\ref{proofp+a^k+a^l}, where the array will be presented in a more professional and compact form.
\[\begin{array}{:r:r|r:}\multicolumn{1}{c}{k}&\multicolumn{1}{c}{\ell}&\multicolumn{1}{c}{32769^k+32769^\ell}\\
\hdashline
0\pmod{2}&1\pmod{2}&\\
\cdashline{1-2}
1\pmod{2}&0\pmod{2}&\multirow{-2}{*}{$32769^0+32769^1\pmod{5}$}\\
\hdashline
1\pmod{2}&1\pmod{2}&32769^1+32769^1\pmod{29}\\
\hdashline
0\pmod{2}&0\pmod{2}&32769^0+32769^0\pmod{113}\\
\hdashline
\multicolumn{3}{c}{1245\pmod{32770}}\end{array}\]

The following table demonstrates our article's main results. The cells with \colorbox{yellow}{yellow color} represent the new results in our article. The cells with \colorbox{green}{green color} represent improved results on previously studied cases, except for the already known $a=2$ square-exponent bound noted below. For any cell without ``$\le$'', the result in the cell is sharp. Although we consider the case of sets like $U\cup\overline{U}$ in our paper, there is almost no difference in principle between studying sets like $U\cup\overline{U}$ and studying sets like $U$, so the results we provide in the table are related to sets like $U$. Here $\pi_a(n)$ represents the number of primitive odd prime factors of $a^n-1$. The bound $\min\omega(M)\le4$ for $\Upsilon_2^\square$ is already implicit in the progression constructed in \cite{CX2025}; see also the later optimality result for complete avoidance in \cite{XC2026}.
{\setlength{\tabcolsep}{3pt}\begin{table}[H]
{\scriptsize\begin{tabular}{cccccccccc}
\hline
\multicolumn{3}{|c|}{$\min\omega(M)$} & \multicolumn{1}{c|}{$U_a,V_a$} & \multicolumn{1}{c|}{$U_a\cup V_a$} & \multicolumn{1}{c|}{$\Upsilon_a,\Psi_a,\Omega_a$} & \multicolumn{1}{c|}{$\Upsilon_a^\square,\Psi_a^\square$} & \multicolumn{1}{c|}{$\Omega_a^\square$} & \multicolumn{1}{c|}{$\begin{array}{c}
 \Upsilon_a\cup\Psi_a\\ \Psi_a\cup\Omega_a\\ \Omega_a\cup\Upsilon_a
\end{array}$} & \multicolumn{1}{c|}{$\Upsilon_a\cup\Psi_a\cup\Omega_a$} \\ \hline
\multicolumn{3}{|c|}{$\pi_a(1)\ge3$} & \multicolumn{1}{c|}{} & \multicolumn{1}{c|}{\cellcolor{yellow}} & \multicolumn{3}{c|}{} & \multicolumn{1}{c|}{\cellcolor{yellow}} & \multicolumn{1}{c|}{\cellcolor{yellow}$\le4$} \\ \cline{1-3} \cline{10-10}
\multicolumn{3}{|c|}{$\pi_a(1)=2$} & \multicolumn{1}{c|}{} & \multicolumn{1}{c|}{\multirow{-2}{*}{\cellcolor{yellow}3}} & \multicolumn{3}{c|}{} & \multicolumn{1}{c|}{\multirow{-2}{*}{\cellcolor{yellow}$\le3$}} & \multicolumn{1}{c|}{} \\ \cline{1-3} \cline{5-5} \cline{9-9}
\multicolumn{3}{|c|}{$\pi_a(1)=1$} & \multicolumn{1}{c|}{\multirow{-3}{*}{2 (trivial)}} & \multicolumn{1}{c|}{\cellcolor{yellow}$\le13$} & \multicolumn{3}{c|}{\multirow{-3}{*}{2 (trivial)}} & \multicolumn{1}{c|}{unknown} & \multicolumn{1}{c|}{\multirow{-2}{*}{unknown}} \\ \hline
\multicolumn{1}{|c|}{} & \multicolumn{2}{c|}{$\pi_a(2)\ge3$} & \multicolumn{1}{c|}{\cellcolor{yellow}} & \multicolumn{1}{c|}{\cellcolor{yellow}} & \multicolumn{1}{c|}{\cellcolor{yellow}4} & \multicolumn{1}{c|}{\cellcolor{green}} & \multicolumn{1}{c|}{\cellcolor{yellow}$\le4$} & \multicolumn{1}{c|}{\cellcolor{yellow}4} & \multicolumn{1}{c|}{\cellcolor{yellow}4} \\ \cline{2-3} \cline{6-6} \cline{8-10}
\multicolumn{1}{|c|}{} & \multicolumn{2}{c|}{$\pi_a(2)=2$} & \multicolumn{1}{c|}{\multirow{-2}{*}{\cellcolor{yellow}3}} & \multicolumn{1}{c|}{\multirow{-2}{*}{\cellcolor{yellow}3}} & \multicolumn{1}{c|}{} & \multicolumn{1}{c|}{\cellcolor{green}} & \multicolumn{1}{c|}{\cellcolor{yellow}$\le6$} & \multicolumn{1}{c|}{} & \multicolumn{1}{c|}{} \\ \cline{2-5} \cline{8-8}
\multicolumn{1}{|c|}{} & \multicolumn{1}{c|}{} & \multicolumn{1}{c|}{$a=2$} & \multicolumn{1}{c|}{7 (\cite{Chen2024})} & \multicolumn{1}{c|}{$\le19$ (\cite{CS1975})} & \multicolumn{1}{c|}{} & \multicolumn{1}{c|}{\cellcolor{green}} & \multicolumn{1}{c|}{\cellcolor{yellow}$\le7$} & \multicolumn{1}{c|}{} & \multicolumn{1}{c|}{} \\ \cline{3-5} \cline{8-8}
\multicolumn{1}{|c|}{} & \multicolumn{1}{c|}{} & \multicolumn{1}{c|}{$a=2^2+1$} & \multicolumn{1}{c|}{\cellcolor{yellow}6} & \multicolumn{1}{c|}{\cellcolor{yellow}$\le13$} & \multicolumn{1}{c|}{} & \multicolumn{1}{c|}{\cellcolor{green}} & \multicolumn{1}{c|}{\cellcolor{yellow}} & \multicolumn{1}{c|}{} & \multicolumn{1}{c|}{} \\ \cline{3-5}
\multicolumn{1}{|c|}{} & \multicolumn{1}{c|}{} & \multicolumn{1}{c|}{$a=2^3+1$} & \multicolumn{1}{c|}{\cellcolor{yellow}5} & \multicolumn{1}{c|}{\cellcolor{yellow}$\le8$} & \multicolumn{1}{c|}{} & \multicolumn{1}{c|}{\cellcolor{green}} & \multicolumn{1}{c|}{\cellcolor{yellow}} & \multicolumn{1}{c|}{} & \multicolumn{1}{c|}{} \\ \cline{3-5}
\multicolumn{1}{|c|}{} & \multicolumn{1}{c|}{} & \multicolumn{1}{c|}{$a=2^4+1$} & \multicolumn{1}{c|}{\cellcolor{yellow}} & \multicolumn{1}{c|}{\cellcolor{yellow}$\le7$} & \multicolumn{1}{c|}{} & \multicolumn{1}{c|}{\cellcolor{green}} & \multicolumn{1}{c|}{\cellcolor{yellow}} & \multicolumn{1}{c|}{} & \multicolumn{1}{c|}{} \\ \cline{3-3} \cline{5-5}
\multicolumn{1}{|c|}{} & \multicolumn{1}{c|}{} & \multicolumn{1}{c|}{$a=2^5+1$} & \multicolumn{1}{c|}{\cellcolor{yellow}} & \multicolumn{1}{c|}{\cellcolor{yellow}$\le7$} & \multicolumn{1}{c|}{} & \multicolumn{1}{c|}{\cellcolor{green}} & \multicolumn{1}{c|}{\cellcolor{yellow}} & \multicolumn{1}{c|}{} & \multicolumn{1}{c|}{} \\ \cline{3-3} \cline{5-5}
\multicolumn{1}{|c|}{} & \multicolumn{1}{c|}{} & \multicolumn{1}{c|}{$a=2^9+1$} & \multicolumn{1}{c|}{\cellcolor{yellow}} & \multicolumn{1}{c|}{\cellcolor{yellow}$\le7$} & \multicolumn{1}{c|}{} & \multicolumn{1}{c|}{\cellcolor{green}} & \multicolumn{1}{c|}{\cellcolor{yellow}} & \multicolumn{1}{c|}{} & \multicolumn{1}{c|}{} \\ \cline{3-3} \cline{5-5}
\multicolumn{1}{|c|}{} & \multicolumn{1}{c|}{} & \multicolumn{1}{c|}{$a=2^{17}+1$} & \multicolumn{1}{c|}{\multirow{-4}{*}{\cellcolor{yellow}4}} & \multicolumn{1}{c|}{\cellcolor{yellow}$\le7$} & \multicolumn{1}{c|}{} & \multicolumn{1}{c|}{\cellcolor{green}} & \multicolumn{1}{c|}{\cellcolor{yellow}} & \multicolumn{1}{c|}{} & \multicolumn{1}{c|}{} \\ \cline{3-5}
\multicolumn{1}{|c|}{} & \multicolumn{1}{c|}{\multirow{-8}{*}{$\pi_a(2)=1$}} & \multicolumn{1}{c|}{other $a$} & \multicolumn{1}{c|}{\cellcolor{yellow}$\le6$} & \multicolumn{1}{c|}{\cellcolor{yellow}$\le1722$} & \multicolumn{1}{c|}{} & \multicolumn{1}{c|}{\multirow{-10}{*}{\cellcolor{green}$\le4$}} & \multicolumn{1}{c|}{\multirow{-7}{*}{\cellcolor{yellow}$\le6$}} & \multicolumn{1}{c|}{} & \multicolumn{1}{c|}{} \\ \cline{2-5} \cline{7-8}
\multicolumn{1}{|c|}{\multirow{-11}{*}{$\pi_a(1)=0$}} & \multicolumn{1}{c|}{$\pi_a(2)=0$} & \multicolumn{1}{c|}{$a=3$} & \multicolumn{1}{c|}{\cellcolor{green}10} & \multicolumn{1}{c|}{\cellcolor{yellow}$\le74$} & \multicolumn{1}{c|}{\multirow{-10}{*}{unknown}} & \multicolumn{1}{c|}{\cellcolor{yellow}$\le6$} & \multicolumn{1}{c|}{\cellcolor{yellow}$\le9$} & \multicolumn{1}{c|}{\multirow{-10}{*}{unknown}} & \multicolumn{1}{c|}{\multirow{-10}{*}{unknown}} \\ \hline
& & & Theorem \ref{p+a^k} & Theorem \ref{p+-a^k} & Theorem \ref{p+a^k+a^l} & \multicolumn{2}{c}{Theorem \ref{p+squarepowers}} & \multicolumn{2}{c}{Final Remarks (Section \ref{p+-union})}
\end{tabular}}
\end{table}}

The paper is organized as follows. In Section~\ref{preliminaries} and \ref{seccorrespondence}, we introduce key concepts and some propositions. In Section~\ref{proofp+a^k},\ref{proofp+-a^k},\ref{proofp+a^k+a^l} and \ref{proofp+squarepowers}, we use theories of covering systems and double covering systems to prove the four main theorems. Moving on to Section~\ref{algorithms}, we present backtracking algorithms for minimally coverable multisets, with and without the $a$-covering condition. In Section~\ref{final-remarks}, we extend the research to the union of exceptional sets and multi-base power sums, and finally discuss $k$-tuple covering systems and propose related conjectures.

We apply double covering systems, and more generally $k$-tuple covering systems, to these exceptional sets. Related applications of two dimensional covering systems to $a^m-b^n$ were also studied by Granville and Pappalardi \cite{GP2026}.
We show that these multiple covering systems govern the arithmetic structure of exceptional sets arising from additive forms involving primes and power sequences.
Exploiting this framework, we explicitly determine the underlying arithmetic progressions and prove their minimality  in a wide range of cases.

Unless stated otherwise, sets in this article are ordinary sets; collections of moduli are regarded as multisets. Let $a \geq 2$ be an integer.

Here is a table of notation that frequently appears in this paper.

\begin{table}[H]
    \centering
    \begin{tabular}{l|l}
    \hline
        $p,q,p_i$&prime numbers.\\
        $a$ & a base number. \\
        $k,\ell$ & exponent numbers.\\
        $m,m_i$ & moduli.\\
        $r_i,r_{i,j}$& residues.\\
        $\{x+M\cdot h\}_{h=1}^\infty,\{y+M\cdot h\}_{h=1}^\infty$&arithmetic progressions.\\
        $M$ & common difference of arithmetic progression.\\
        $x,y$ & initial terms of arithmetic progressions.\\
        $v_{p}(c)$& the largest exponent $v$ such that $p^v$ divides $c$.\\
        \multirow{2}{*}{$e_a(M)$}&the order of $a \pmod{M'}$, where $M'$ is the largest divisor of $M$\\
        &that is relatively prime to $a$.\\
        $\pi_a(n)$& the number of primitive odd prime factors of $a^n-1$.\\
        $\mathbb S$&set of square numbers.\\
        $U_a,V_a,\Upsilon_a,\Psi_a,\Omega_a,\Upsilon_a^\square,\Psi_a^\square,\Omega_a^\square$& sumsets of the primes with certain other sets.\\
    \hline
    \end{tabular}
\end{table}

\section{Preliminaries}\label{preliminaries}

\subsection{Definitions}\label{secdefinitions} First we state the following definitions of covering systems and double covering systems.
\begin{definition}
    For a positive integer $d$, put $d'=d/\prod_{p\mid a}p^{v_p(d)}$, and let $e_a(d)$ be the multiplicative order of $a\pmod{d'}$, with the convention $e_a(d)=1$ when $d'=1$.
\end{definition}
\begin{definition}
    Let $\pi_a(n)$ be the number of primitive odd prime factors of $a^n-1$. 
\end{definition}
\begin{definition}
    The collection $\{r_i \pmod{m_i}\}_{i=1}^n$ is called a \textit{covering system} if $\bigcup_{i=1}^n\left(r_i\pmod{m_i}\right)=\mathbb Z$. We say it is \textit{distinct}, if the moduli are pairwise unequal. 
    We say it is \textit{minimal} if for all $1 \leq j \leq n$, we always have $\bigcup_{\substack{i=1\\i\neq j}}^n \left(r_{i}\pmod{m_i}\right)\neq\mathbb Z$.
\end{definition}

\begin{definition}
Let $\{r_i \pmod{m_i}\}_{i=1}^n$ be a covering system. If we have 
$$\#\{j \mid 1 \leq j \leq n, m_j=m_i\}\le \pi_a(m_i),$$
for all $1 \leq i \leq n$, then we say the covering system is an \textit{$a$-covering system}. And we call a set of primes $\{p_i\}_{i=1}^n$ the \textit{prime set corresponding to that $a$-covering system}, which may not be unique, if $e_a(p_i)=m_i$.   
\end{definition}
All prime sets corresponding to covering systems below consist of pairwise distinct odd primes coprime to the relevant base or bases.

\begin{definition}
    For an $a$-covering system $\{r_i \pmod{m_i}\}_{i=1}^n$ and its corresponding prime set $\{p_i\}_{i=1}^n$, if there exists $\{t_i\}_{i=1}^n$ such that $\{a^k\mid k\in \mathbb Z^+\}\subset\bigcup_{i=1}^n (t_i\pmod{p_i})$, then we say this covering system is a \textit{$U_a$-covering system}. And if $\{-a^k\mid k\in \mathbb Z^+\}\subset\bigcup_{i=1}^n (t_i\pmod{p_i})$, we call it a \textit{$V_a$-covering system}. Also, if $\left(\{a^k\mid k\in \mathbb Z^+\}\cup \{-a^k\mid k\in \mathbb Z^+\}\right)\subset\bigcup_{i=1}^n (t_i\pmod{p_i})$, we call it a \textit{$(U_a\cup V_a)$-covering system}.
\end{definition}
We remark that every $a$-covering system is both $U_a$-covering system and $V_a$-covering system.

Next we introduce the concept of double covering systems.
\begin{definition}
    We assume the notation $\langle r_{i,1},r_{i,2}\rangle\pmod{m_i}$ is short for $(r_{i,1}\pmod{m_i})\times(r_{i,2}\pmod{m_i})$, which is a congruence class in $\mathbb Z\times \mathbb Z$. The collection $\{\langle r_{i,1},r_{i,2}\rangle \pmod{m_i}\}_{i=1}^n$ is called a \textit{double covering system} if 
    $$\bigcup_{i=1}^n\left(\langle r_{i,1},r_{i,2}\rangle\pmod{m_i}\right)=\mathbb Z\times\mathbb Z.$$
    We say a double covering system is \textit{minimal} if for all $j\in\{1,2,\dots,n\}$, we always have 
    $$\bigcup_{\substack{i=1\\i\neq j}}^n \left(\langle r_{i,1},r_{i,2}\rangle\pmod{m_i}\right)\neq\mathbb Z\times \mathbb Z.$$
\end{definition}

\begin{definition}
    Suppose that there is a double covering system $\{\langle r_{i,1},r_{i,2}\rangle, \langle r_{i,3},r_{i,4}\rangle,\dots,\langle r_{i,2N_i-1},r_{i,2N_i}\rangle\pmod{m_i}\}_{i=1}^n$ and a prime set $\{p_i\}_{i=1}^n$ such that $e_a(p_i)=m_i$. If there exists $\{t_i\}_{i=1}^n$ such that 
    \begin{equation}
        a^{r_{i,1}}+a^{r_{i,2}}\equiv a^{r_{i,3}}+a^{r_{i,4}}\equiv\dots\equiv a^{r_{i,2N_i-1}}+a^{r_{i,2N_i}}\equiv t_i\pmod{p_i}, \tag{$\star$}
    \end{equation}
    then we say the double covering system is an \textit{$\Upsilon_a$- double covering system}. And we call a set of primes $\{p_i\}_{i=1}^n$, which may not be unique, the \textit{prime set corresponding to that $\Upsilon_a$-double covering system}. If we adjust the condition to $$ a^{r_{i,1}}-a^{r_{i,2}}\equiv a^{r_{i,3}}-a^{r_{i,4}}\equiv\dots\equiv a^{r_{i,2N_i-1}}-a^{r_{i,2N_i}}\equiv t_i\pmod{p_i} $$and$$ -a^{r_{i,1}}-a^{r_{i,2}}\equiv -a^{r_{i,3}}-a^{r_{i,4}}\equiv\dots\equiv -a^{r_{i,2N_i-1}}-a^{r_{i,2N_i}}\equiv t_i\pmod{p_i}, $$
    then we get the definition of \textit{$\Omega_a$-double covering system} and \textit{$\Psi_a$-double covering system}, respectively. 
\end{definition}

Equivalently, the existence of a $\Upsilon_a$-double covering system amounts to the existence of a corresponding prime set and residues $t_i$ such that
$\{a^k+a^\ell\mid k,\ell\in\mathbb Z^+\}\subset\bigcup_{i=1}^n(t_i\pmod{p_i})$. For the reverse implication, collect, for each prime, all pairs of residues modulo $e_a(p_i)$ satisfying $a^r+a^s\equiv t_i\pmod{p_i}$, and omit any empty groups. The analogous statements hold for $\Psi_a$- and $\Omega_a$-double covering systems.
\begin{definition}
    If there is a double covering system with prime set satisfying $$\left(\{a^k+a^\ell\mid k,\ell\in \mathbb Z^+\}\cup \{-a^k-a^\ell\mid k,\ell\in \mathbb Z^+\}\right)\subset\bigcup_{i=1}^n (t_i\pmod{p_i}),$$ then we say the double covering system is a \textit{$\left(\Upsilon_a\cup\Psi_a\right)-$double covering system}. And we can similarly define \textit{$(\Psi_a\cup\Omega_a)-$double covering system}, \textit{$(\Omega_a\cup\Upsilon_a)-$double covering system} and \textit{$(\Upsilon_a\cup\Psi_a\cup\Omega_a)-$double covering system}. 
\end{definition}
Finally, we will give the definition of square double covering systems.
\begin{definition}
    The collection $\{\langle r_{i,1},r_{i,2}\rangle \pmod{m_i}\}_{i=1}^n$ is called a \textit{square double covering system} if $$\bigcup_{i=1}^n\left(\langle r_{i,1},r_{i,2}\rangle\pmod{m_i}\right)\supseteq\mathbb S\times\mathbb S.$$
\end{definition}

\begin{definition}
    Suppose that there is a square double covering system $\{\langle r_{i,1},r_{i,2}\rangle, \langle r_{i,3},r_{i,4}\rangle,\dots,\langle r_{i,2N_i-1},r_{i,2N_i}\rangle\pmod{m_i}\}_{i=1}^n$ and a prime set $\{p_i\}_{i=1}^n$ such that $e_a(p_i)=m_i$. 
    If there exists $\{t_i\}_{i=1}^n$ such that $$ a^{r_{i,1}}+a^{r_{i,2}}\equiv a^{r_{i,3}}+a^{r_{i,4}}\equiv\dots\equiv a^{r_{i,2N_i-1}}+a^{r_{i,2N_i}}\equiv t_i\pmod{p_i} ,$$
    then we say the double covering system is an \textit{$\Upsilon^\square_a-$ double covering system}. 
    And we say a set of primes $\{p_i\}_{i=1}^n$, which may not be unique, is the \textit{prime set corresponding to that $\Upsilon_a^\square-$double covering system}. 
\end{definition}
Similarly, we can define \textit{$\Psi^\square_a-$ double covering systems} and \textit{$\Omega^\square_a-$ double covering systems}.

Equivalently, such a square double covering system exists if and only if there are a corresponding prime set and residues $t_i$ satisfying $\{a^k+a^\ell\mid k,\ell\in\mathbb S\}\subset\bigcup_{i=1}^n(t_i\pmod{p_i})$. The reverse implication follows by collecting all pairs of square residues satisfying the corresponding congruence and omitting empty groups. The analogous statements hold for $\Psi_a^\square$- and $\Omega_a^\square$-double covering systems.
\subsection{Results on covering systems}
As a preparatory step, we classify minimally coverable multisets with at most $6$ entries. A multiset of moduli is called coverable if some choice of residues gives a covering system, and minimally coverable if none of its proper submultisets is coverable, with residues allowed to be reselected. We need two lemmas to simplify the calculation.
\begin{lemma}[Jenkin and Simpson \cite{Jenkin2003}]\label{lcmlemma}
    In a minimal covering system $\{r_1\pmod{m_1},\dots,r_n\pmod{m_n}\}$, if the $\prod_{i=1}^{w} p_{i}^{\nu_{i}}$ is the prime factorization of $\operatorname{lcm}(m_1,\dots,m_n)$, then\[\sum_{i=1}^{w} \nu _{i} \left ( p_{i}-1  \right ) +1\le n.\]
\end{lemma}
\begin{lemma}[Chen {\cite[Lemma 2.1]{Chen2024}}]\label{Chen}
Let $\{m_1, \dots, m_t\}$ be a sequence and let $a_1, \dots, a_t$ be integers such that
\[
\bigcup_{i=1}^t (a_i \pmod{m_i}) = \mathbb{Z}.
\]
If $p$ is a prime and $\{a_i : p \mid m_i\}$ does not contain a complete residue system modulo $p$, then $\{m_i : 1 \leq i \leq t, p \nmid m_i\}$ is a coverable sequence. In particular, if $\{m_1, \dots, m_t\}$ is a coverable sequence and $|\{i : p \mid m_i\}| < p$, then $\{m_i : p \nmid m_i\}$ is also a coverable sequence.
\end{lemma}
The following proposition classifies all minimally coverable multisets with at most $6$ entries. 
\begin{proposition}\label{covering-system}
For $n=1,2,3,4,5,6$, all minimally coverable multisets $\{m_i\}_{i=1}^n$ are listed below.

\end{proposition}
\begin{table}[H]
\centering
\small
\begin{tabularx}{\textwidth}{|l|>{\raggedright\arraybackslash}X|}
\hline
$n$ & \multicolumn{1}{c|}{Minimally coverable multisets with $n$ entries} \\
\hline
1 & [1] \\
\hline
2 & [2,2] \\
\hline
3 & [2,4,4], [3,3,3] \\
\hline
4 & [4,4,4,4], [3,3,6,6], [2,6,6,6], [2,4,8,8], [2,3,6,6], [2,3,3,6] \\
\hline
5 & [5,5,5,5,5], [4,4,6,6,6], [4,4,4,8,8], [3,6,6,6,6], [3,4,4,6,6], 
    [3,3,9,9,9], [3,3,6,12,12], [3,3,4,6,12], [3,3,4,4,6], [2,8,8,8,8], 
    [2,6,6,12,12], [2,4,12,12,12], [2,4,8,16,16], [2,4,6,12,12], 
    [2,4,6,6,12], [2,3,6,12,12], [2,3,4,12,12], [2,3,4,6,12], 
    [2,3,3,12,12], [2,3,3,4,12] \\
\hline
6 & [6,6,6,6,6,6], [5,5,5,5,10,10], [4,6,6,6,8,8], [4,4,8,8,8,8], 
    [4,4,6,6,12,12], [4,4,4,12,12,12], [4,4,4,8,16,16], [4,4,4,6,12,12], 
    [4,4,4,6,6,12], [3,6,6,9,9,9], [3,6,6,6,12,12], [3,4,6,6,12,12], 
    [3,4,6,6,8,8], [3,4,6,6,6,12], [3,4,4,6,12,12], [3,4,4,4,12,12], 
    [3,4,4,4,6,12], [3,3,12,12,12,12], [3,3,9,9,18,18], [3,3,6,18,18,18], 
    [3,3,6,12,24,24], [3,3,6,9,18,18], [3,3,6,9,9,18], [3,3,6,8,12,24], 
    [3,3,6,8,8,12], [3,3,4,12,12,12], [3,3,4,6,24,24], [3,3,4,6,8,24], 
    [3,3,4,6,8,8], [3,3,4,4,12,12], [3,3,4,4,4,12], [2,10,10,10,10,10], 
    [2,8,8,12,12,12], [2,8,8,8,16,16], [2,6,12,12,12,12], [2,6,8,8,12,12], 
    [2,6,6,18,18,18], [2,6,6,12,24,24], [2,6,6,9,18,18], [2,6,6,9,9,18], 
    [2,6,6,9,9,9], [2,6,6,8,12,24], [2,6,6,8,8,12], [2,5,10,10,10,10], 
    [2,5,5,10,10,10], [2,5,5,5,10,10], [2,5,5,5,5,10], [2,4,16,16,16,16], 
    [2,4,12,12,24,24], [2,4,8,24,24,24], [2,4,8,16,32,32], [2,4,8,12,24,24], 
    [2,4,8,12,12,24], [2,4,6,12,24,24], [2,4,6,8,24,24], [2,4,6,8,12,24], 
    [2,4,6,6,24,24], [2,4,6,6,8,24], [2,3,12,12,12,12], [2,3,8,8,12,12], 
    [2,3,6,18,18,18], [2,3,6,12,24,24], [2,3,6,9,18,18], [2,3,6,9,9,18], 
    [2,3,6,9,9,9], [2,3,6,8,12,24], [2,3,6,8,8,12], [2,3,4,12,24,24], 
    [2,3,4,8,24,24], [2,3,4,8,12,24], [2,3,4,6,24,24], [2,3,4,6,8,24], 
    [2,3,3,18,18,18], [2,3,3,12,24,24], [2,3,3,9,18,18], [2,3,3,9,9,18], 
    [2,3,3,8,12,24], [2,3,3,8,8,12], [2,3,3,4,24,24], [2,3,3,4,8,24] \\
\hline
\end{tabularx}
\end{table}
\begin{proof}
The computational process of this proposition can be found in Section~\ref{alg-n}.
\end{proof}

\subsection{Catalan-Mihailescu Theorem}
Finally, we introduce the Catalan-Mihailescu theorem, which we will use later in the classification of $a$ in Theorem~\ref{p+a^k}. 
\begin{lemma}\label{Catalan}
    The only solution in the natural numbers of $x^a-y^b=1$ for $a, b > 1, x, y > 0$ is $x = 3, a = 2, y = 2, b = 3$.
\end{lemma}
\begin{proof}
The proof can be found in \cite{Mihailescu2004}.
\end{proof}

\section{Correspondence between certain covering systems and arithmetic progressions}\label{seccorrespondence}

\subsection{Construction of arithmetic progressions from covering systems}
We first state that from certain covering systems we can construct certain arithmetic progressions avoiding numbers representable in certain forms. 
\begin{proposition}\label{Ua-exist}
Let $a \geq 2$ be an integer. 
If there exists a $U_a$-covering system, a $V_a$-covering system, or a $U_a\cup V_a$-covering system, then there exists an arithmetic progression $\{x+M\cdot h\}_{h=1}^{\infty}$ whose intersection with $U_a$, $V_a$, or $U_a\cup V_a$, respectively, has asymptotic density zero, and $\frac{M}{2}$ is the product of primes in the prime set corresponding to that covering system.
\end{proposition}
\begin{proof}
    Let $\{r_i \pmod{m_i}\}_{i=1}^n$ be a $U_a$-covering system corresponding to the prime set $\{p_i\}_{i=1}^n$. By the Chinese Remainder Theorem, there exists an arithmetic progression $x \pmod{2p_1p_2\dots p_n}$ satisfying
\[
x \equiv a^{r_i} \pmod{p_i}, \quad i=1,2,\dots,n\quad\text{and}\quad x\equiv a-1\pmod2.
\]
Let $M=2p_1p_2\dots p_n$. For any positive integer $s$ with $s \equiv x \pmod{M}$, if $s = a^k + p$, where $k$ is a positive integer and $p$ is a prime, then there exists at least one index $i$ such that $k \equiv r_i \pmod{m_i}$. Thus $$p = s - a^k \equiv a^{r_i} - a^{r_i} \equiv 0 \pmod{p_i}.$$
So $p = p_i$ and $s = a^k + p_i$. This implies that the asymptotic density of integers in $x \pmod{M}$ which can be expressed in the form $a^k + p$ is zero. The proofs for the $V_a$ and $U_a\cup V_a$ cases are similar. 
\end{proof}

\subsection{Correspondence between $U_a$-covering systems and arithmetic progressions}
Next, we prove a key proposition that establishes a bridge between covering systems and arithmetic progressions avoiding numbers of the form $p + a^k$. 
\begin{proposition}\label{Ua-equivalance}
    Let $y$ be an integer with parity different from that of $a$. If there exists an integer $k$ such that $1\le k \le e_a(M)$ and $(y-a^k,M) = 1$, then there exists a constant $c_a>0$ which depends only on $a$, such that the lower asymptotic density of $\{y+M\cdot h\}_{h=1}^{\infty}\cap U_a$ is at least $\frac{c_a}{e_a(M)\phi(M)}$.
\end{proposition}

The strategy for proving this proposition is similar to that in \cite{ChenSun2004} and \cite{Sun2010}. We need some additional lemmas to prove it, starting with a result from sieve theory. 
\begin{lemma}\label{lemsieve}
Let $\alpha, \beta, \kappa, \lambda$ be integers satisfying $\alpha \beta \neq 0$, $(\alpha, \beta)=1$, $2 \mid \alpha \beta$, $(\kappa, \lambda)=1$, and $1 \leq \kappa \leq \log^{A} x$. Then as $x \to \infty$, uniformly for all $\alpha, \beta, \kappa$ and $\lambda$, we have
\[
\begin{aligned}
    &\#\{p: p \leq x, p \equiv \lambda \pmod{\kappa}, \alpha p + \beta = p'\}\\
\leq& 8 \prod_{p>2} \left(1 - \frac{1}{(p-1)^2}\right) \prod_{\substack{2<p \mid \kappa \alpha \beta}} \frac{p-1}{p-2} \frac{x}{\phi(\kappa) \log^2 x} \left(1 + O_{A}\left(\frac{\log\log x}{\log x}\right)\right).
\end{aligned}
\]
\end{lemma}
\begin{proof}
This is \cite[Theorem 3.12]{HR1974}. 
\end{proof}
By this lemma and the estimate given in \cite{Wrench1961}:
\[
\prod_{p \geq 3} \left(1 - \frac{1}{(p-1)^2}\right) = 0.66016\ldots, 
\]
we obtain the following corollary. 
\begin{lemma}\label{lemsievecoro}
Let $b,h,m$ be integers with $2 \mid m$, $m > 0$, $h>0$, $m \mid h$ and $(b,m)=1$. Then
\[
\#\{p: p \leq x, p \equiv b \pmod{m}, p + h \text{ is prime}\} \leq 5.2814 \prod_{\substack{p>2,p|h}} \frac{p-1}{p-2} \frac{x}{\phi(m) \log^2 x}
\]
for all sufficiently large $x$ depending on $m$. 
\end{lemma}

Let $M,u,v$ be integers with $M>0$, $2\mid M$ and $(v,M)=1$. Define
\[
r(n,M,u,v)=\#\{(k,p)\mid n=a^k+p,\ k\in\mathbb Z^+,\ p\text{ is prime},\ k\equiv u\pmod{e_a(M)},\ p\equiv v\pmod M\}.
\]
Next, we study the first and second moments of these values. 
\begin{lemma}\label{lemrsum}
We have 
\[
\sum_{n \leq x} r(n,M,u,v) = \frac{x}{e_a(M)\phi(M)\log a} + o(x).
\]
\end{lemma}

\begin{proof} 
By the Prime Number Theorem for arithmetic progressions, we have
\[
\sum_{\substack{p \leq x, p \equiv v \pmod{M}}} 1 = \frac{x}{\phi(M)\log x} + O\left(\frac{x}{\log^2 x}\right).
\]
For the lower bound, restrict to $a^k\le x/\log x$. The number of such positive integers $k\equiv u\pmod{e_a(M)}$ is
$\log x/(e_a(M)\log a)+O_{a,M}(\log\log x)$. Hence
\[
\sum_{n \leq x} r(n,M,u,v) \geq \sum_{\substack{a^k \leq x/\log x, \\ k \equiv u\pmod{e_a(M)}}} 1 \sum_{\substack{p \leq x - x/\log x, \\ p \equiv v \pmod{M}}} 1 = \frac{x}{e_a(M)\phi(M)\log a} + o(x),
\]
\[
\sum_{n \leq x} r(n,M,u,v) \leq \sum_{\substack{a^k \leq x, \\ k \equiv u \pmod{e_a(M)}}} 1 \sum_{\substack{p \leq x, \\ p \equiv v \pmod{M}}} 1 = \frac{x}{e_a(M)\phi(M)\log a} + o(x).
\]
This completes the proof of the lemma.
\end{proof}
Next, we give an explicit version of Mertens' theorem. 
\begin{lemma}\label{lemmertens}
We have 
\[
\prod_{\substack{3 \leqslant p \leqslant x}} \left(1 - \frac{1}{p}\right)^{-1} \leqslant 0.922913686 \log x, \quad x \geqslant 74.
\]
\end{lemma}
\begin{proof}
This is \cite[Lemma 3]{ChenSun2004}. 
\end{proof}

\begin{lemma}\label{Zsigmondy}
Let \( a > b > 0 \) be coprime integers. Then for any integer \( n \geq 1 \), there exists a prime number \( p \) (called a primitive prime divisor) such that \( p \mid a^n - b^n \) and \( p \nmid a^k - b^k \) for any positive integer \( k < n \),
with the following exceptions:
\begin{itemize}
    \item \( n = 1, a - b = 1 \), 
    \item \( n = 2, a + b \) is a power of $2$, 
    \item \( (a, b, n) = (2, 1, 6) \). 
\end{itemize}
\end{lemma}
\begin{proof}
This is the Zsigmondy-Carmichael Theorem, proved in \cite{Zsigmondy1892, Carmichael1913}. 
\end{proof}

\begin{lemma}
For any integer $a\geq 2$, \( K_a=72 \) satisfies the following two conditions:
\begin{enumerate}
    \item $(a^2-1)^{\frac{K_a}{4}-1}> 2a$,
\item For any $x\ge K_a$, \( V(x)=\prod_{\frac{x}{2}<k\leq x}(a^k-1) \) contains at least $36$ distinct odd prime factors.
\end{enumerate}
\end{lemma}
\begin{proof}
    Since $a\ge2$, we have $(a^2-1)^{\frac{K_a}{4}-1}=(a^2-1)^{17}>a^{17}>2a$. By Lemma \ref{Zsigmondy}, for $n>6$, \( a^n-1 \) always has at least one (odd) primitive prime divisor. There are $\lfloor x\rfloor-\lfloor x/2\rfloor\ge36$ integer exponents $k$ with $x/2<k\le x$. Each corresponding factor $a^k-1$ has an odd primitive prime divisor, and these divisors are distinct because their multiplicative orders are different. Hence the product contains at least $36$ distinct odd prime factors.
\end{proof}
We can now prove a lemma analogous to \cite[Lemma 4]{ChenSun2004}. 
\begin{lemma}\label{lemSa}
Let $a\ge2$ be an integer. For every positive integer $d$, define
\[
f_a(d)=
\begin{cases}
\displaystyle\prod_{p\mid d}\frac{1}{p-2},&\text{if $d$ is square-free and $(d,2a)=1$},\\
0,&\text{otherwise}.
\end{cases}
\]
We have
\[
S_a:=\sum_{\substack{d=1 \\ (a,d)=1}}^{\infty} \frac{f_a(d)}{e_a(d)} <\infty, 
\]
where $e_a(d)$ is defined in Definition 1. 
\end{lemma}

\begin{proof}
Set
\[
w_a(r)=\sum_{e_a(d)=r}f_a(d),\qquad W_a(x)=\sum_{r\le x}w_a(r).
\]
Then
\[
S_a=\sum_{d\ge1}\frac{f_a(d)}{e_a(d)}=\sum_{r\ge1}\frac{w_a(r)}{r}.
\]
Let
\[
V_a(x)=\prod_{x/2<k\le x}(a^k-1),\qquad x\ge72.
\]
If $f_a(d)>0$ and $e_a(d)\le x$, some multiple of $e_a(d)$ lies in $(x/2,x]$, so $d\mid V_a(x)$. Let $q_1<\cdots<q_n$ be all the distinct odd prime divisors of $V_a(x)$, and let $p_1<\cdots<p_n$ be the first $n$ odd primes coprime to $a$. Then $p_i\le q_i$. Let $r_1<\cdots<r_m=p_n$ be all odd primes up to $p_n$. We have
\[
r_1\cdots r_m\le p_1\cdots p_n\prod_{p\mid a}p\le a q_1\cdots q_n\le aV_a(x).
\]
The preceding lemma gives $n\ge36$, hence $r_m\ge157$. By Schoenfeld \cite{Schoenfeld1976},
\[
\log2+\sum_{i=1}^m\log r_i>r_m\left(1-\frac{5}{7\log r_m}\right).
\]
On the other hand,
\[
\log2+\sum_{i=1}^m\log r_i
\le\log2+\log a+\log a\sum_{x/2<k\le x}k
\le2x^2\log a.
\]
Consequently, $r_m<3x^2\log a$. Using Lemma~\ref{lemmertens} and
$\prod_{p\ge3}(1-(p-1)^{-2})=0.66016\ldots$ from \cite{Wrench1961}, we obtain
\[
\begin{aligned}
W_a(x)&\le\sum_{d\mid V_a(x)}f_a(d)
 =\prod_{i=1}^n\left(1+\frac1{q_i-2}\right)\\
&\le\prod_{i=1}^n\frac{(p_i-1)^2}{(p_i-2)p_i}
       \prod_{i=1}^n\left(1-\frac1{p_i}\right)^{-1}\\
&\le\frac{0.922913686}{0.66016}\log r_m
 \ll_a\log x.
\end{aligned}
\]
Partial summation now gives
\[
\sum_{r\ge72}\frac{w_a(r)}r
=\int_{72}^{\infty}\frac{W_a(t)}{t^2}\,dt-\frac{W_a(71)}{72}<\infty.
\]
The finitely many terms with $r<72$ are finite as well, so $S_a<\infty$.
\end{proof}
The following result is analogous to \cite[Equation (5)]{ChenSun2004}. 
\begin{lemma} \label{lemrsquaresum}
There exists a constant $C_a>0$, depending only on $a$, such that for all sufficiently large $x$ (with the threshold allowed to depend on $a$ and $M$),
\[
\sum_{n \leq x} r(n,M,u,v)^2 \leq C_a \frac{x}{e_a(M)\phi(M)}.
\]
\end{lemma}
\begin{proof} 
Let $E=e_a(M)$, $L=\log x/\log a$, and $T_a=\prod\limits_{p>2,\ p\mid a}\frac{p-1}{p-2}$. For $q=[E,e_a(d)]$ and $N=\lfloor L/q\rfloor$, we have the bound
\[
\sum_{\substack{1\le k\le L\\q\mid k}}(L-k+E)
=N(L+E)-\frac{qN(N+1)}2
\le\frac{L^2}{2q}+\frac{EL}{q}
=\frac{L^2}{2q}\left(1+\frac{2E}{L}\right),
\]
uniformly in $d$. Since $E$ is fixed, $5.2814(1+2E/L)\le5.2815$ for all sufficiently large $x$. By Lemma \ref{lemsievecoro}, we have
\begin{align*}
&\sum_{n \leq x} r(n,M,u,v)\bigl(r(n,M,u,v) - 1\bigr)\\
&= 2\#\bigl\{(k_1,k_2,p_1,p_2) \mid a^{k_1} + p_1 = a^{k_2} + p_2 \leq x,\, k_1 > k_2, \\
&\quad\,\,\, k_1 \equiv k_2 \equiv u \pmod{e_a(M)},\, p_1 \equiv p_2 \equiv v \pmod{M}\bigr\} \\
&\leq \sum_{\begin{subarray}{c}
    1 \leq k_2 < k_1 \leq \log x/\log a\\ k_1 \equiv k_2 \equiv u \pmod{e_a(M)}\\M\mid a^{k_1}-a^{k_2}
\end{subarray}} 2\#\bigl\{p_1 : p_1 \leq x,\, p_1 \equiv v\pmod{M},\, p_1 + a^{k_1} - a^{k_2} \text{ is prime}\bigr\} \\
&\leq 5.2814 \frac{2x}{\phi(M)\log^2 x} \sum_{\substack{1 \leq k_2 < k_1 \leq \log x/\log a \\ k_1 \equiv k_2 \equiv u \pmod{e_a(M)}}} \prod_{\substack{p>2,p|a^{k_1}-a^{k_2}}} \frac{p-1}{p-2} \\
&\leq 5.2814T_a \frac{2x}{\phi(M)\log^2 x} \sum_{\substack{1 \leq k \leq \log x/\log a \\ k \equiv 0 \pmod{e_a(M)}}} \left(\frac{\log x}{e_a(M)\log a} - \frac{k}{e_a(M)} + 1\right) \prod_{\substack{p>2\\p\mid a^k - 1}} \left(1 + \frac{1}{p-2}\right) \\
&= 5.2814 T_a \frac{2x}{\phi(M)\log^2 x} \sum_{\substack{1 \leq k \leq \log x/\log a \\ k \equiv 0 \pmod{e_a(M)}}} \left(\frac{\log x}{e_a(M)\log a} - \frac{k}{e_a(M)} + 1\right) \sum_{d|a^k - 1} f_a(d) \\
&= 5.2814 T_a \frac{2x}{e_a(M)\phi(M)\log^2 x} \sum_{d \leq x} f_a(d) \sum_{\substack{1 \leq k \leq \log x/\log a \\ e_a(M)\mid k,\, e_a(d)\mid k}} \left(\frac{\log x}{\log a} - k + e_a(M)\right) \\
&\leq 5.2815 T_a \frac{x}{e_a(M)\phi(M)\log^2 a} \sum_{\substack{d \leq x }}  \frac{f_a(d)}{[e_a(M),e_a(d)]} \\
&\leq 5.2815 T_a \frac{x}{e_a(M)\phi(M)\log^2 a}  \sum_{\substack{d\geq 1 \\ (a,d)=1}} \frac{f_a(d)}{e_a(d)}                                                  \\
&\leq 5.2815 S_a T_a \frac{x}{e_a(M)\phi(M)\log^2 a}. 
\end{align*}
By Lemma \ref{lemrsum} and the above inequality, for sufficiently large $x$, we have
\[
\begin{aligned}
    \sum_{n \leq x} r(n,M,u,v)^2 =& \sum_{n \leq x} r(n,M,u,v)\bigl(r(n,M,u,v) - 1\bigr) + \sum_{n \leq x} r(n,M,u,v)\\
\leq&  (5.2816 S_aT_a+\log a) \frac{x}{e_a(M)\phi(M)\log^2 a}.
\end{aligned}
\]
This completes the proof of Lemma~\ref{lemrsquaresum}.
\end{proof}
We can now prove the following key lemma, analogous to \cite[Theorem 1]{ChenSun2004}. 
\begin{lemma} \label{lemdensity}
Let $M,u,v$ be integers with $M > 0$, $2 \mid M$ and $(v,M)=1$. Then there exists a constant $c_a>0$ such that for sufficiently large $x$, we have
\[
\#\{n \mid n \leq x,\, r(n,M,u,v) > 0\} > c_a \frac{x}{e_a(M)\phi(M)}.
\]
\end{lemma}

\begin{proof} 
By Lemma \ref{lemrsum}, the Cauchy-Schwarz inequality, and Lemma \ref{lemrsquaresum}, for sufficiently large $x$, we have
\begin{align*}
\left(\frac{x}{e_a(M)\phi(M)\log a} + o(x)\right)^2 &= \left(\sum_{n \leq x} r(n,M,u,v)\right)^2 \\
& \leq  \#\{n \mid n \leq x,\, r(n,M,u,v) > 0\} \sum_{n \leq x} r(n,M,u,v)^2\\ 
&\leq (5.2816S_aT_a+\log a) \frac{x}{e_a(M)\phi(M)\log^2 a} \#\{n \mid n \leq x,\, r(n,M,u,v) > 0\}.
\end{align*}
Let $c_a=\frac{0.99}{(5.2816S_aT_a+\log a)}$. Then for sufficiently large $x$, we have
\[
\#\{n \mid n \leq x,\, r(n,M,u,v) > 0\} > c_a \frac{x}{e_a(M)\phi(M)}.
\]
This completes the proof of Lemma \ref{lemdensity}.
\end{proof}

Now we are ready to prove Proposition \ref{Ua-equivalance}.
\begin{proof}[Proof of Proposition \ref{Ua-equivalance}]
Choose $u\in\{1,\ldots,e_a(M)\}$ with $(y-a^u,M)=1$, and choose $v\equiv y-a^u\pmod M$. Then $(v,M)=1$. By the standing assumptions on $M$, any positive integer $k\equiv u\pmod{e_a(M)}$ satisfies $a^k\equiv a^u\pmod M$: this follows from the definition of the order on the part of $M$ coprime to $a$, and from parity on the remaining factor $2$, if present. Hence every $n$ counted by $r(n,M,u,v)>0$ satisfies $n\equiv y\pmod M$. Lemma~\ref{lemdensity} therefore gives
\[
\#\{0<n\le x:n\equiv y\pmod M,\ n\in U_a\}
\ge\#\{n\le x:r(n,M,u,v)>0\}
>c_a\frac{x}{e_a(M)\phi(M)}.
\]
Changing from the positive residue class to $\{y+Mh\}_{h=1}^{\infty}$ affects only finitely many terms, so the claimed lower asymptotic density follows.
\end{proof}
The following proposition, together with Proposition~\ref{Ua-equivalance}, establishes a correspondence between certain covering systems and arithmetic progressions avoiding numbers of the form $p+a^k$. 

\begin{proposition}\label{Ua-covering}
    Let $y$ be an integer with parity different from that of $a$. If there is no integer $k$ such that $1\le k \le e_a(M)$ and $(y-a^k,M) = 1$, then the arithmetic progression $\{y+M\cdot h\}_{h=1}^{\infty}$ is contained, up to finitely many initial terms, in an arithmetic progression obtained from a $U_a$-covering system, and the density of $\{y+M\cdot h\}_{h=1}^{\infty}\cap U_a$ is $0$.
\end{proposition}

\begin{proof}
Let $p_1,\ldots,p_t$ be those odd prime divisors of $M$ for which $y\equiv a^r\pmod{p_i}$ has a solution. For each $i$, put $m_i=e_a(p_i)$ and choose $0\le r_i<m_i$ with $y\equiv a^{r_i}\pmod{p_i}$.
For any positive integer $r$, choose $1\le k\le e_a(M)$ with $k\equiv r\pmod{e_a(M)}$. The standing assumptions give $a^r\equiv a^k\pmod M$, and hence $(y-a^r,M)>1$. Since $a$ and $y$ have opposite parity, some odd prime $p_i$ divides $y-a^r$. Thus $r\equiv r_i\pmod{m_i}$. The residue classes $\{r_i\pmod{m_i}\}_{i=1}^t$ therefore cover all positive integers and, by periodicity, all integers. They form an $a$-covering system with corresponding prime set $\{p_i\}_{i=1}^t$.
Put $M_0=2p_1\cdots p_t$. Since $M_0\mid M$, the original progression lies in the residue class $y\pmod{M_0}$ constructed from this covering system. Moreover, if $n$ belongs to the original progression and $n=p+a^k$, the covering property forces $p=p_i$ for some $i$. Such representations give only $O_{a,M}(\log x)$ positive integers up to $x$. Thus $\{y+Mh\}_{h=1}^{\infty}\cap U_a$ has asymptotic density zero.
\end{proof}

\subsection{Correspondence between $V_a$-covering systems and arithmetic progressions}
Now we discuss $V_a$-covering systems. We first prove a proposition similar to Proposition~\ref{Ua-equivalance}.
\begin{proposition}\label{Va-equivalance}
    Let $y$ be an integer with parity different from that of $a$. If there exists an integer $k$ such that $1\le k \le e_a(M)$ and $(y+a^k,M) = 1$, then there exists a constant $d_a>0$ which depends only on $a$, such that the lower asymptotic density of $\{y+M\cdot h\}_{h=1}^{\infty}\cap V_a$ is at least $\frac{d_a}{e_a(M)\phi(M)}$.
\end{proposition}

The proof of this proposition is similar to that of Proposition \ref{Ua-equivalance}. We require the following lemmas. 
\begin{lemma}\label{lemsrum}
Let $M,u,v$ be integers with $M>0$, $2\mid M$ and $(v,M)=1$. For $x\ge a$, define
\[
\begin{aligned}
s_x(n,M,u,v)=\#\bigl\{(k,p)\mid{}&n=-a^k+p,\ k\in\mathbb Z^+,\ a^k\le x,\\
&p\text{ is prime},\ k\equiv u\pmod{e_a(M)},\ p\equiv v\pmod M\bigr\}.
\end{aligned}
\]
Then, as $x\to\infty$,
\[
\sum_{|n|\le x}s_x(n,M,u,v)=\frac{x}{e_a(M)\phi(M)\log a}+o(x).
\]
\end{lemma}

\begin{proof}
The proof is similar to that of Lemma~\ref{lemrsum}. We omit the details. 
\end{proof}

\begin{lemma}\label{lem}
There exists a constant $D_a>0$, depending only on $a$, such that for all sufficiently large $x$,
\[
\sum_{|n|\le x}s_x(n,M,u,v)^2\le D_a\frac{x}{e_a(M)\phi(M)}.
\]
\end{lemma}
\begin{proof}
Repeat the second-moment argument in Lemma~\ref{lemrsquaresum}. Here $a^k\le x$ and $|n|\le x$ imply $p\le2x$. The off-diagonal terms are therefore bounded by the same sieve estimate with $2x$ in place of the prime bound $x$, while the exponent range remains $k\le\log x/\log a$. The resulting absolute factor is absorbed into $D_a$, and the diagonal terms are bounded by Lemma~\ref{lemsrum}.
\end{proof}

\begin{lemma}\label{lemsdensity}
Let $M,u,v$ be integers with $M>0$, $2\mid M$ and $(v,M)=1$. There exists a constant $d_a>0$, depending only on $a$, such that for all sufficiently large $x$,
\[
\#\{n:0<n\le x,\ s_x(n,M,u,v)>0\}>d_a\frac{x}{e_a(M)\phi(M)}.
\]
\end{lemma}
\begin{proof}
By the Cauchy--Schwarz inequality and the preceding two lemmas,
\[
\#\{n:|n|\le x,\ s_x(n,M,u,v)>0\}
\ge(1+o(1))\frac{x}{D_a e_a(M)\phi(M)\log^2 a}.
\]
The contribution of nonpositive $n$ is negligible, since
\[
\#\{n:-x\le n\le0,\ s_x(n,M,u,v)>0\}
\le\sum_{a^k\le x}\pi(a^k)
=O_a(x/\log x)=o(x).
\]
Subtracting these terms proves the assertion, for example with $d_a=(2D_a\log^2 a)^{-1}$ and sufficiently large $x$.
\end{proof}

\begin{proof}[Proof of Proposition \ref{Va-equivalance}]
Choose $u\in\{1,\ldots,e_a(M)\}$ with $(y+a^u,M)=1$, and choose $v\equiv y+a^u\pmod M$. Then $(v,M)=1$. As in the proof of Proposition~\ref{Ua-equivalance}, every positive $k\equiv u\pmod{e_a(M)}$ satisfies $a^k\equiv a^u\pmod M$. Hence $s_x(n,M,u,v)>0$ implies $n\equiv y\pmod M$, and Lemma~\ref{lemsdensity} gives
\[
\#\{0<n\le x:n\equiv y\pmod M,\ n\in V_a\}
\ge\#\{0<n\le x:s_x(n,M,u,v)>0\}
>d_a\frac{x}{e_a(M)\phi(M)}.
\]
The difference between the positive residue class and $\{y+Mh\}_{h=1}^{\infty}$ is finite, so this proves the required lower asymptotic density.
\end{proof}
The following proposition, together with Proposition~\ref{Va-equivalance}, gives a correspondence between certain covering  systems and arithmetic progressions avoiding numbers of the form $p - a^k$. 
\begin{proposition}\label{Va-covering}
    Let $y$ be an integer with parity different from that of $a$. If there is no integer $k$ such that $1\le k \le e_a(M)$ and $(y+a^k,M) = 1$, then the arithmetic progression $\{y+M\cdot h\}_{h=1}^{\infty}$ is contained, up to finitely many initial terms, in an arithmetic progression obtained from a $V_a$-covering system, and the density of $\{y+M\cdot h\}_{h=1}^{\infty}\cap V_a$ is $0$.
\end{proposition}
\begin{proof}
The proof follows by an argument similar to that for Proposition \ref{Ua-covering}.
\end{proof}
\subsection{Correspondence between certain double covering systems and arithmetic progressions}
Now we turn our attention to the connection involving double covering systems. 
\begin{proposition}\label{Upsilona-equivalance}
    Let $y$ be an odd integer. If there exist integers $k$ and $\ell$ such that $1\le k,\ell \le e_a(M)$ and $(y-a^k-a^\ell,M) = 1$, then there exists a constant $c_a>0$ which depends only on $a$, such that the lower asymptotic density of $\{y+M\cdot h\}_{h=1}^{\infty}\cap \Upsilon_a$ is at least $\frac{c_a}{e_a(M)\phi(M)}$.
\end{proposition}
\begin{proof}
    We can treat $y-a^\ell$ as a whole. By Proposition \ref{Ua-equivalance}, there exists a constant $c_a>0$ which depends only on $a$, such that the lower asymptotic density of $\{y-a^\ell+M\cdot h\}_{h=1}^{\infty}\cap U_a$ is at least $\frac{c_a}{e_a(M)\phi(M)}$. In other words, the lower asymptotic density of the set $\{y-a^\ell+M\cdot h\mid \text{there exists an integer }  u\text{ and a prime } p \text{ such that }y-a^\ell+M\cdot h=p+a^u\}$ is at least $\frac{c_a}{e_a(M)\phi(M)}$. It follows that the lower asymptotic density of $\{y+M\cdot h\mid \text{there exists an integer } u\text{ and prime } p \text{ such that }y+M\cdot h=p+a^u+a^\ell\}$ is at least $\frac{c_a}{e_a(M)\phi(M)}$, which yields the desired conclusion.
\end{proof}
Using similar methods (and considering Propositions \ref{Ua-equivalance} and \ref{Va-equivalance}), we can prove the following analogous propositions.
\begin{proposition}\label{Psia-equivalance}
    Let $y$ be an odd integer. If there exist integers $k$ and $\ell$ such that $1\le k,\ell \le e_a(M)$ and $(y+a^k+a^\ell,M) = 1$, then there exists a constant $d_a>0$ which depends only on $a$, such that the lower asymptotic density of $\{y+M\cdot h\}_{h=1}^{\infty}\cap \Psi_a$ is at least $\frac{d_a}{e_a(M)\phi(M)}$.
\end{proposition}
\begin{proposition}\label{Omegaa-equivalance}
    Let $y$ be an odd integer. If there exist integers $k$ and $\ell$ such that $1\le k,\ell \le e_a(M)$ and $(y+a^k-a^\ell,M) = 1$, then there exists a constant $c_a>0$ which depends only on $a$, such that the lower asymptotic density of $\{y+M\cdot h\}_{h=1}^{\infty}\cap \Omega_a$ is at least $\frac{c_a}{e_a(M)\phi(M)}$.
\end{proposition}

The following proposition is similar to Proposition~\ref{Ua-exist}. 
\begin{proposition}\label{Upsilona-exist}
If there exists a $\Upsilon_a$-double covering system, then there exists an arithmetic progression $\{x+M\cdot h\}_{h=1}^\infty$ whose intersection with $\Upsilon_a$ has asymptotic density zero, and $\frac{M}{2}$ is the product of primes in the prime set corresponding to that covering system.
\end{proposition}

\begin{proof}
    Let $\{\langle r_{i,1},r_{i,2}\rangle, \langle r_{i,3},r_{i,4}\rangle,\dots,\langle r_{i,2N_i-1},r_{i,2N_i}\rangle\pmod{m_i}\}_{i=1}^n$ be a $\Upsilon_a$-double covering system corresponding to the prime set $\{p_i\}_{i=1}^n$. By the Chinese Remainder Theorem, there exists an arithmetic progression $x \pmod{2p_1p_2\dots p_n}$ satisfying
\[
x \equiv a^{r_{i,1}}+a^{r_{i,2}}\equiv \dots\equiv a^{r_{i,2N_i-1}}+a^{r_{i,2N_i}} \pmod{p_i}, \quad i=1,2,\dots,n\quad\text{and}\quad x\equiv 1\pmod2.
\]
Let $M=2p_1p_2\dots p_n$. For any positive integer $s$ with $s \equiv x \pmod{M}$, if $s = a^k+a^\ell + p$, where $k,\ell$ are positive integers and $p$ is a prime, then there exist indices $i,j$ such that $k \equiv r_{i,2j-1} \pmod{m_i}$ and $\ell\equiv r_{i,2j}\pmod{m_i}$. Thus we have $$p = s - a^k-a^\ell \equiv a^{r_{i,2j-1}} + a^{r_{i,2j}}-a^{r_{i,2j-1}} - a^{r_{i,2j}} \equiv 0 \pmod{p_i}.$$
So $p = p_i$ and $s = a^k + a^\ell+ p_i$. This implies that the asymptotic density of integers in $x \pmod{M}$ which can be expressed in the form $a^k+a^\ell + p$ is zero.
\end{proof}

The method above can be applied to prove the corresponding results for $\Psi_a,\Omega_a,\Upsilon_a^\square,\Psi_a^\square,\Omega_a^\square$ and their unions, and we omit the details here.

The following proposition is similar to Propositions~\ref{Ua-covering} and ~\ref{Va-covering}. 
\begin{proposition}\label{Upsilona-covering}
    Let $y$ be an odd integer. If there do not exist integers $k$ and $\ell$ such that $1\le k,\ell\le e_a(M)$ and $(y-a^k-a^\ell,M)=1$, then the arithmetic progression $\{y+Mh\}_{h=1}^{\infty}$ is contained, up to finitely many initial terms, in an arithmetic progression obtained from a $\Upsilon_a$-double covering system, and $\{y+Mh\}_{h=1}^{\infty}\cap\Upsilon_a$ has asymptotic density zero.
\end{proposition}
\begin{proof}
Let $p_1,\ldots,p_t$ be those odd prime divisors of $M$ for which $a^r+a^s\equiv y\pmod{p_i}$ has a solution, and put $m_i=e_a(p_i)$. For each $i$, let
$\langle r_{i,1},r_{i,2}\rangle,\ldots,\langle r_{i,2N_i-1},r_{i,2N_i}\rangle$
be all solution pairs modulo $m_i$, with representatives between $0$ and $m_i-1$.
For any positive integers $s,t$, reduce both exponents to $\{1,\ldots,e_a(M)\}$. The standing assumptions on $M$ preserve their powers modulo $M$, so the hypothesis gives $(y-a^s-a^t,M)>1$. Since $y-a^s-a^t$ is odd, some odd prime divisor $p_i$ of $M$ satisfies $a^s+a^t\equiv y\pmod{p_i}$. Thus $(s,t)$ lies in one of the selected pairs of residue classes. By periodicity, these pairs cover $\mathbb Z\times\mathbb Z$ and form a $\Upsilon_a$-double covering system.
Put $M_0=2p_1\cdots p_t$. The original progression is contained in the residue class $y\pmod{M_0}$ constructed from this system. If $n=p+a^k+a^\ell$ belongs to that progression, the covering property forces $p=p_i$ for some $i$. There are only $O_{a,M}((\log x)^2)$ such positive integers up to $x$, which proves the zero-density assertion.
\end{proof}

\subsection{Conjugates results}
We now consider propositions related to the ``conjugates'' of these sets. Using the same method as in Proposition \ref{Ua-exist} for $\overline{U_a}$, we find that a $U_a-$covering system can generate an arithmetic progression $\{x+M\cdot h\}_{h=1}^{\infty}$ whose intersection with $\overline{U_a}$ has asymptotic density zero, and which also satisfies that its intersection with $U_a$ has asymptotic density zero. We thus obtain the following proposition.
\begin{proposition}\label{+-prime}
    If there exists a $U_a-$covering system, then there exists an arithmetic progression $\{x+M\cdot h\}_{h=1}^{\infty}$ whose intersection with $U_a\cup\overline{U_a}$ has asymptotic density zero, and $\frac{M}{2}$ is the product of primes in the prime set corresponding to that covering system.
\end{proposition}
The conclusion above also holds for $V_a$ and $U_a\cup V_a$. Using the method in Proposition \ref{Upsilona-exist}, we can further show that the conclusion holds for $\Upsilon_a,\Psi_a,\Omega_a,\Upsilon_a^\square,\Psi_a^\square,\Omega_a^\square$ and their unions as well.

We have another useful proposition with respect to conjugates of sets. 
\begin{proposition}\label{+-prime-equivalence}
    Let $y$ be an integer with parity different from that of $a$, and put $A=\{y+Mh\}_{h=1}^{\infty}$. Then $A\cap U_a$ has asymptotic density zero if and only if $A\cap(U_a\cup\overline{U_a})$ has asymptotic density zero.
\end{proposition}
\begin{proof}
The reverse implication follows from inclusion. Suppose that $A\cap U_a$ has asymptotic density zero. By Proposition~\ref{Ua-equivalance}, no integer $k$ with $1\le k\le e_a(M)$ satisfies $(y-a^k,M)=1$. The proof of Proposition~\ref{Ua-covering} therefore provides a finite set of odd prime divisors $p_i$ of $M$ such that, for every positive $k$, some $p_i$ divides $y-a^k$. If $n=a^k-p$ belongs to $A$, the same divisibility forces $p=p_i$. Such representations yield only $O_{a,M}(\log x)$ positive integers up to $x$. Thus $A\cap\overline{U_a}$ has asymptotic density zero, and so does $A\cap(U_a\cup\overline{U_a})$.
\end{proof}
The analogous equivalence between a set and its union with its conjugate is immediate for $V_a$ and $\Psi_a$, since their conjugates contain only negative integers. For $\Upsilon_a$ and $\Omega_a$, the corresponding covering criteria give the same conclusion: the prime in a representation is confined to a finite set, leaving only $O_{a,M}((\log x)^2)$ positive integers up to $x$. For the square-exponent sets, we use only the sufficient constructions in Proposition~\ref{+-prime}. In particular, to study the zero-density intersections with $U_a\cup\overline{U_a}$, it suffices to study the intersections with $U_a$.

\section{Proof of Theorem \ref{p+a^k}}\label{proofp+a^k}
In this section we prove Theorem~\ref{p+a^k}. 
According to Proposition \ref{+-prime-equivalence}, for all subsequent conclusions and proofs, there is no difference between $U_a$ and $\left(U_a\cup\overline{U_a}\right)$, with the same applied to $V_a$, and we only care about the propositions on $U_a$ and $V_a$. 

By combining Propositions \ref{Ua-equivalance}, \ref{Ua-covering}, \ref{Va-equivalance} and \ref{Va-covering}, we know that $\{x+M\cdot h\}_{h=1}^\infty\cap U_a$ has asymptotic density zero if and only if $\{-x+M\cdot h\}_{h=1}^\infty\cap V_a$ has asymptotic density zero. Thus, we only discuss the case for $U_a$, and all conclusions on $\min\omega(M)$ also hold for $V_a$.

By Propositions~\ref{Ua-equivalance}, \ref{Ua-covering} and \ref{Ua-exist}, any admissible progression yields an $a$-covering system whose corresponding primes are odd divisors of $M$. Passing to a minimally coverable submultiset and reselecting its residues if necessary gives an admissible progression with some initial value $x_0$ and
\[
M_0=2p_1\cdots p_n\mid M,\qquad \omega(M_0)=n+1\le\omega(M).
\]
Conversely, every $a$-covering system with $n$ congruences gives an admissible common difference with $n+1$ distinct prime divisors. Thus minimizing $\omega(M)$ is equivalent to minimizing $n$, and at the minimum we have $M_0=M$ because $M$ is square-free.
\begin{proof}[Proof of Theorem \ref{p+a^k}\ref{even}]
The corresponding result for arithmetic progressions contained entirely in $\mathcal U$ was proved by Chen in \cite{Chen2024}; see also Chen, Dai, and Li \cite{CDL2025}. We present an alternative proof using Proposition \ref{covering-system}. Using the following $2$-covering system with its corresponding prime set, we know by Proposition \ref{Ua-exist} that $\{11184810h+7629217\}_{h=1}^\infty\cap U_2$ has asymptotic density zero. This shows that $\min\omega(M)\le7$.
\[\begin{array}{:r|r:}
\multicolumn{1}{c}{r_i\pmod{m_i}}&\multicolumn{1}{c}{t_i\pmod{p_i}}\\
\hdashline
0\pmod2&1\pmod3\\
0 \pmod3 &1\pmod7\\
1\pmod4&2\pmod5\\
3\pmod8&8\pmod{17}\\
7\pmod{12}&11\pmod{13}\\
23\pmod{24}&121\pmod{241}\\
\hdashline
\multicolumn{2}{c}{7629217\pmod{11184810}}
\end{array}\]
Consider the primitive odd prime factors of $2^i-1$, and we have the following table.
\begin{center}
\begin{tabular}{|c|c|l|}
\hline
$i$ & $\pi_2(i)$ & Primitive odd prime factors \\
\hline
2 & 1 & 3 \\
3 & 1 & 7 \\
4 & 1 & 5 \\
5 & 1 & 31 \\
6 & 0 &  \\
8 & 1 & 17 \\
9 & 1 & 73 \\
10 & 1& 11\\
12 & 1 & 13 \\
16 & 1 & 257 \\
18 & 1&19\\
24 & 1&241\\
32 & 1&65537\\
\hline
\end{tabular}
\end{center}
We can verify that among the covering systems with $n$ moduli where $n\le 6$, as listed in the table of Proposition \ref{covering-system}, only the moduli set $\{2,3,4,8,12,24\}$ satisfies the condition $\#\{j\in\{1,\dots,n\}\mid m_j=m_i\}\le \pi_a(m_i)$. Therefore, there exists exactly one possible multiset of moduli for a $2$-covering system with at most 6 moduli. This implies that $\omega(M)\ge 7$ and $\omega(M)=7$ if and only if $M=11184810$.
This completes the proof of Theorem~\ref{p+a^k}\ref{even}.
\end{proof}
\begin{proof}[Proof of Theorem \ref{p+a^k}\ref{composite}]
Let $q$ be an odd prime divisor of $a-1$. Choose $x$ such that $x\equiv1\pmod q$ and $x\equiv a+1\pmod2$, and consider the equation $x+2qh=a^m+p$. Since $a\equiv1\pmod q$, reduction modulo $q$ gives $p\equiv0\pmod q$. Because $p$ is prime, it follows that $p=q$.

Thus every representable term in the progression is of the form $a^m+q$, and there are $O(\log X)$ such terms up to $X$. The intersection therefore has asymptotic density zero. Conversely, if $M=2q$ and this intersection has asymptotic density zero, Proposition~\ref{Ua-equivalance} gives $q\mid x-a^m$ for every positive integer $m$, since $x-a^m$ is odd. Taking $m=1,2$ and using $(a,q)=1$ yields $q\mid a-1$ and $x\equiv1\pmod q$. The parity condition gives $x\equiv q+1\pmod{2q}$ when $a$ is odd, and $x\equiv1\pmod{2q}$ when $a$ is even. The case $M=2$ is excluded by Proposition~\ref{Ua-equivalance}. Therefore, Theorem~\ref{p+a^k}\ref{composite} holds.
\end{proof}
\begin{proof}[Proof of Theorem \ref{p+a^k}\ref{prime}]

Suppose that \(a = 2^m + 1\). By the reduction above, we minimize the number of moduli in an $a$-covering system, in which each modulus $m$ appears at most $\pi_a(m)$ times.
We will mainly use the covering systems in Proposition \ref{covering-system} to find $\min\omega(M)$.

Using Lemma \ref{Catalan}, we know that $2^{m-1}+1$ is a proper prime power if and only if $m=4$, when $2^3+1=3^2$.

For the part of Theorem \ref{p+a^k}\ref{prime}\ref{prime1}, we analyze the case where \(2^{m-1} + 1\) is composite and $m\neq4$, which means $2^{m-1}+1$ has at least two distinct odd prime factors. Note that all odd prime factors of \(a^2 - 1\) must come from $a + 1$, because \((a+1)(a-1) = 2^m \cdot 2 \cdot (2^{m-1} + 1) = 2^{m+1} \cdot (2^{m-1} + 1)\). We thus have $\pi_a(2)\ge2$. Hence, there exists a $U_a$-covering system where $p_1$ and $p_2$ are distinct prime factors of $a+1$.
$$\begin{array}{:r|r:}
\multicolumn{1}{c}{r_i\pmod{m_i}}&\multicolumn{1}{c}{t_i\pmod{p_i}}\\
\hdashline
0 \pmod2 &a^0\pmod {p_1}\\
1\pmod2&a^1\pmod {p_2}\\
\hdashline
\multicolumn{2}{c}{M=2p_1p_2}
\end{array}$$
Since $\pi_a(1)=0$, we know that $\omega(M)>2$. Because the multiset of moduli of a minimal covering system with two moduli is uniquely $\{2,2\}$, we conclude that $\omega(M)=3$ if and only if $e_a(p_1)=e_a(p_2)=2$, which means $p_1\mid a+1$ and $p_2\mid a+1$.

Then for the part of Theorem \ref{p+a^k}\ref{prime}\ref{prime2}, since $2^{m-1}+1$ is a proper prime power if and only if $m=4$, when $2^3+1=3^2$, we only need to consider the cases where \(2^{m-1} + 1\) is prime or $m=4$. If $m>1$ and \(2^{m-1} + 1\) is prime, it must be a Fermat prime, which implies that \(m-1\) is also a power of two.

When $m = 4$, $a = 17$, we have $\pi_a(2) = 1$ with prime factor $3$; $\pi_a(3) = 1$ with prime factor $307$; $\pi_a(4) = 2$ with prime factors $5$ and $29$. Considering covering systems with at most $4$ moduli, we have the following construction. 
\[\begin{array}{:r|r:}
\multicolumn{1}{c}{r_i\pmod{m_i}}&\multicolumn{1}{c}{t_i\pmod{p_i}}\\
\hdashline
0\pmod2&1\pmod 3\\
1 \pmod4 &17\pmod {5}\\
3\pmod4&12\pmod {29}\\
\hdashline
\multicolumn{2}{c}{592 \pmod {870}  }
\end{array}\]
Consequently, we conclude that the minimum value of $\omega(M)$ is $4$, and $M$ can be taken as $870$.

When $m = 5$, $a = 33$, $\pi_a(2) = 1$ with prime factor $17$; $\pi_a(3) = 1$; $\pi_a(4) = 2$ with prime factors $5$ and $109$. Here, considering covering systems with at most $3$ moduli, we have the following construction: 
\[\begin{array}{:r|r:}
\multicolumn{1}{c}{r_i\pmod{m_i}}&\multicolumn{1}{c}{t_i\pmod{p_i}}\\
\hdashline
0\pmod2&1\pmod {17}\\
1 \pmod4 &33\pmod 5\\
3\pmod4&33^3\pmod {109}\\
\hdashline
\multicolumn{2}{c}{12938\pmod{18530} }
\end{array}\]
Therefore, we conclude that the minimum $\omega(M)$ is $4$, and $M$ can take the value $18530$.

When $m = 9$, $a = 513$, $\pi_a(2) = 1$ with prime factor $257$; $\pi_a(3) = 3$ with prime factors $7$, $139$, $271$; $\pi_a(4) = 2$ with prime factors $5$, $26317$. Considering covering systems with at most $3$ moduli, we have the following construction: 
\[\begin{array}{:r|r:}
\multicolumn{1}{c}{r_i\pmod{m_i}}&\multicolumn{1}{c}{t_i\pmod{p_i}}\\
\hdashline
0\pmod2&1\pmod {257}\\
1 \pmod4 &513\pmod 5\\
3\pmod4&513^3\pmod {26317}\\
\hdashline
\multicolumn{2}{c}{60870708\pmod{67634690} }
\end{array}\quad\begin{array}{:r|r:}
\multicolumn{1}{c}{r_i\pmod{m_i}}&\multicolumn{1}{c}{t_i\pmod{p_i}}\\
\hdashline
0\pmod3&1\pmod 7\\
1 \pmod3 &513\pmod{139}\\
2\pmod3&513^2\pmod{271}\\
\hdashline
\multicolumn{2}{c}{234172\pmod{527366}  }
\end{array}\]
Therefore, we conclude that the minimum $\omega(M)$ is $4$, and $M$ can take the values $67634690$ and $527366$.

When $m = 17$, $a = 131073$, $\pi_a(2) = 1$ with prime factor $65537$; $\pi_a(3) = 4$ with prime factors $19$, $31$, $283$, $103069$; $\pi_a(4) = 3$ with prime factors $5$, $397$, $4327489$. Here we consider covering systems with at most $3$ moduli, and we have the following construction: 
\[\begin{array}{:r|r:}
\multicolumn{1}{c}{r_i\pmod{m_i}}&\multicolumn{1}{c}{t_i\pmod{p_i}}\\
\hdashline
0\pmod2&1\pmod {65537}\\
1 \pmod4 &131073\pmod {p_1}\\
3\pmod4&131073^3\pmod {p_2}\\
\hdashline
\multicolumn{2}{c}{\scriptstyle M=2\times 65537\times p_1p_2\;(p_1,p_2\in \left \{ 5,397,4327489 \right \},\ p_1\ne p_2  )}
\end{array}\quad\begin{array}{:r|r:}
\multicolumn{1}{c}{r_i\pmod{m_i}}&\multicolumn{1}{c}{t_i\pmod{p_i}}\\
\hdashline
0\pmod3&1\pmod {p_1}\\
1 \pmod3 &131073\pmod {p_2}\\
2\pmod3&131073^2\pmod {p_3}\\
\hdashline
\multicolumn{2}{c}{\scriptstyle M=2p_1p_2p_3\;(p_1,p_2,p_3\in \left \{ 19,31,283,103069 \right \},\ p_i\ne p_j\ (i\ne j)  )}
\end{array}\]
Therefore, we conclude that the minimum $\omega(M)$ is $4$, and $M$ can take the values $260181890$, $2836106465930$, $225186853394842$, $333374$, $121415282$, $1108404026$, $1808448674$.

When $m = 3$ and $a = 9$, we have $\pi_a(2) = 1$ with prime factor $5$; $\pi_a(3) = 2$ with prime factors $7$ and $13$; $\pi_a(4) = 1$ with prime factor $41$; $\pi_a(6) = 1$ with prime factor $73$; $\pi_a(8) = 2$ with prime factors $17$ and $193$. Considering covering systems with at most $4$ moduli, we have the following construction. 
\[\begin{array}{:r|r:}
\multicolumn{1}{c}{r_i\pmod{m_i}}&\multicolumn{1}{c}{t_i\pmod{p_i}}\\
\hdashline
0\pmod2&1\pmod {5}\\
1 \pmod4 &9\pmod {41}\\
3\pmod8&9^3\pmod {17}\\
7\pmod8&9^7\pmod {193}\\
\hdashline
\multicolumn{2}{c}{197096\pmod{1345210} }
\end{array}\quad\begin{array}{:r|r:}
\multicolumn{1}{c}{r_i\pmod{m_i}}&\multicolumn{1}{c}{t_i\pmod{p_i}}\\
\hdashline
0\pmod2&1\pmod 5\\
1 \pmod3 &9\pmod 7\\
2\pmod3&9^2\pmod {13}\\
3\pmod6&9^3\pmod {73}\\
\hdashline
\multicolumn{2}{c}{32776\pmod{66430}  }
\end{array}\]
Consequently, we conclude that the minimum value of $\omega(M)$ is $5$, and $M$ may take the values $1345210$ and $66430$.

When $m=2$, $a=5$. The number of primitive odd prime factors for its various exponents is shown in the following table:

\begin{center}
\begin{tabular}{|c|c|l|}
\hline
$i$ & $\pi_5(i)$ & Primitive odd prime factors \\
\hline
2 & 1 & 3 \\
3 & 1 & 31 \\
4 & 1 & 13 \\
5 & 2 & 11, 71 \\
6 & 1 & 7 \\
8 & 1 & 313 \\
9 & 2 & 19, 829 \\
12 & 1 & 601 \\
16 & 2 & 17, 11489 \\
\hline
\end{tabular}
\end{center}

Considering covering systems with at most 5 moduli, we have the following construction:
\[\begin{array}{:r|r:}
\multicolumn{1}{c}{r_i\pmod{m_i}}&\multicolumn{1}{c}{t_i\pmod{p_i}}\\
\hdashline
0\pmod2&1\pmod {3}\\
1 \pmod4 &5\pmod {13}\\
3\pmod8&{5^3}\pmod {313}\\
7\pmod{16}&{5^7}\pmod {17}\\
15\pmod{16}&{5^{15}}\pmod {11489}\\
\hdashline
\multicolumn{2}{c}{ 4628047234 \pmod {4768371582} }
\end{array}\quad\begin{array}{:r|r:}
\multicolumn{1}{c}{r_i\pmod{m_i}}&\multicolumn{1}{c}{t_i\pmod{p_i}}\\
\hdashline
0\pmod2&1\pmod 3\\
0 \pmod3 &1\pmod {31}\\
1\pmod4&5\pmod {13}\\
1\pmod6&5\pmod {7}\\
11\pmod{12}&5^{11}\pmod {601}\\
\hdashline
\multicolumn{2}{c}{5137228 \pmod {10172526}  }
\end{array}\]
Therefore, we conclude that the minimum $\omega(M)$ is 6, and $M=4768371582$ or $10172526$.

When $m=1$, $a=3$, we use the algorithm in Section \ref{alg-3} to get the optimal $3-$covering systems with $9$ moduli, $\{3, 4, 6, 8, 9, 16, 16, 18, 18\}$ or $\{3,4,6,8,9,12,18,18,24\}$, whose least common multiples are $144$ and $72$, respectively. Here, we can use twice the product of $9$ primitive prime factors as the common difference to construct an arithmetic progression. The two covering systems are as follows.
\[\begin{array}{:r|r:}
\multicolumn{1}{c}{r_i\pmod{m_i}}&\multicolumn{1}{c}{t_i\pmod{p_i}}\\
\hdashline
0\pmod{3} & 1\pmod{13}\\
1\pmod{4} & 3\pmod{5}\\
3\pmod{8} & 3^3\pmod{41}\\
4\pmod{6} & 3^4\pmod{7}\\
2\pmod{9} & 3^2\pmod{757}\\
7\pmod{16} & 3^7\pmod{17}\\
15\pmod{16} & 3^{15}\pmod{193}\\
14\pmod{18} & 3^{14}\pmod{19}\\
8\pmod{18} & 3^8\pmod{37}\\
\hdashline
\multicolumn{2}{c}{16499851414008 \pmod {65145239332810}} 
\end{array}\quad \begin{array}{:r|r:}
\multicolumn{1}{c}{r_i\pmod{m_i}}&\multicolumn{1}{c}{t_i\pmod{p_i}}\\
\hdashline
2\pmod{3} & 3^2\pmod{13}\\
2\pmod{4} & 3^2\pmod{5}\\
4\pmod{8} & 3^4\pmod{41}\\
3\pmod{6} & 3^3\pmod{7}\\
4\pmod{9} & 3^4\pmod{757}\\
4\pmod{12} & 3^4\pmod{73}\\
7\pmod{18} & 3^{7}\pmod{19}\\
1\pmod{18} & 3^{1}\pmod{37}\\
0\pmod{24} & 1\pmod{6481}\\
\hdashline
\multicolumn{2}{c}{6502836842270544\pmod{9393800553631130}} 
\end{array}\]
Using these systems, we can construct an arithmetic progression with a common difference of $65145239332810$ or $9393800553631130$ and $\omega(M)=10$.

Finally, if $2^{m-1}+1$ is a prime number but $m$ takes a value other than those above, we will show that $\min\omega(M)\in\{4,5,6\}$. Since $\pi_a(1)=0$ and $\pi_a(2)=1$, we know that $\omega(M)\ge4$. By Lemma \ref{Zsigmondy}, we know that for $i\ge2$, $\pi_a(i)\ge1$. We can then conclude that $\min\omega(M)\le6$ using the following $a$-covering system:
$$\begin{array}{:r|r:}
\multicolumn{1}{c}{r_i\pmod{m_i}}&\multicolumn{1}{c}{t_i\pmod{p_i}}\\
\hdashline
0 \pmod2 &a^0\pmod {p_1}\\
0\pmod3&a^0\pmod {p_2}\\
1\pmod4&a^1\pmod {p_3}\\
1\pmod6&a^1\pmod {p_4}\\
11\pmod{12}&a^{11}\pmod {p_5}\\
\hdashline
\multicolumn{2}{c}{M=2\prod_{i=1}^5 p_i}
\end{array}$$
This completes the proof of Theorem~\ref{p+a^k}\ref{prime}. 
\end{proof}
So we finish the proof of Theorem~\ref{p+a^k}. 

\section{Proof of Theorem \ref{p+-a^k}}\label{proofp+-a^k}
In this section we prove Theorem \ref{p+-a^k}. 
According to Proposition \ref{+-prime-equivalence} and the discussion following it, for all subsequent conclusions and proofs, to study $\left((U_a\cup V_a)\cup\overline{(U_a\cup V_a)}\right)$, we only discuss the propositions on $U_a\cup V_a$. 
\begin{proof}[Proof of Theorem \ref{p+-a^k}\ref{+-trivial}]
    When $a-1$ has at least two distinct odd prime factors $p_1$ and $p_2$, take $M = 2p_1p_2$. Choose $x$ such that $x \equiv -1 \pmod{p_1}$, $x \equiv 1 \pmod{p_2}$ and $x\equiv a+1\pmod2$. Such an $x$ exists by the Chinese Remainder Theorem. The following table gives the construction of an arithmetic progression. 

\[\begin{array}{:r|r|r:}
\multicolumn{1}{c}{r_i\pmod{m_i}}&\multicolumn{1}{c}{t_i\pmod{p_i}}&\multicolumn{1}{c}{r_i'\pmod{m_i'}}\\
\hdashline
&-1\pmod{p_1}&0\pmod1\\
0\pmod1&1\pmod {p_2}&\\
\hdashline
\multicolumn{3}{c}{M={2p_1p_2 }}
\end{array}\]

Now suppose $\omega(M)<3$. If $M=2$, then $(x-a,2)=1$ by the parity condition, so Proposition~\ref{Ua-equivalance} excludes this case. Otherwise, $M=2q$ for some odd prime $q$. By Propositions~\ref{Ua-equivalance} and \ref{Va-equivalance}, zero density of the intersection with $U_a\cup V_a$ implies $(x-a,2q)>1$ and $(x+a,2q)>1$. Since $x-a$ and $x+a$ are odd, $q$ divides both, and hence $q\mid2a$, contrary to $(a,q)=1$. Therefore the minimum is $3$ when $\pi_a(1)\ge2$.

Now assume $\pi_a(1)=1$, and let $p_1$ be the unique odd prime divisor of $a-1$. If $a+1$ is not a power of $2$, Lemma~\ref{Zsigmondy} gives $\pi_a(n)\ge1$ for every $n\ge2$.

Consider a covering system with moduli $\{2, 3, 4, 6, 12\}$. For each modulus $m_i$, the number $a^{m_i} - 1$ has at least one primitive prime factor, denoted as $p_2, p_3, \dots, p_6$. We now construct $M$ such that $\omega(M) = 7$, thereby proving the existence of the required arithmetic progression.
\[\begin{array}{:r|r|r:}
\multicolumn{1}{c}{r_i\pmod{m_i}}&\multicolumn{1}{c}{t_i\pmod{p_i}}&\multicolumn{1}{c}{r_i'\pmod{m_i'}}\\
\hdashline
&-1\pmod{p_1}&0\pmod1\\
0\pmod2&1\pmod {p_2}&\\
0 \pmod3 &1\pmod {p_3}&\\
1\pmod4&a\pmod {p_4}&\\
1\pmod6&a\pmod{p_5}&\\
11\pmod{12}&a^{11}\pmod{p_6}&\\
\hdashline
\multicolumn{3}{c}{M={2\prod_{i=1}^{6}p_i }}
\end{array}\]
Similarly, it can be concluded that there exists an arithmetic progression with common difference $M$ (where $\omega(M) \leq 7$) such that its first term satisfies the congruence conditions in the middle column of the table, forcing the asymptotic density to be zero.

If $a$ is of the form $2^m - 1$, then by Lemma \ref{Zsigmondy}, we construct a covering system that does not include $2$ as a modulus as follows:
\[\begin{array}{:r|r|r:}
\multicolumn{1}{c}{r_i\pmod{m_i}}&\multicolumn{1}{c}{t_i\pmod{p_i}}&\multicolumn{1}{c}{r_i'\pmod{m_i'}}\\
\hdashline
&-1\pmod{p_1}&0\pmod1\\
0\pmod3&1\pmod {p_2}&\\
0\pmod4&1\pmod {p_3}&\\
1\pmod6&a\pmod {p_4}&\\
2\pmod8&a^2\pmod {p_5}&\\
2\pmod9&a^2\pmod {p_6}&\\
5\pmod{12}&a^5\pmod {p_7}&\\
6\pmod{16}&a^6\pmod {p_8}&\\
5\pmod{18}&a^5\pmod {p_9}&\\
22\pmod{24}&a^{22}\pmod {p_{10}}&\\
35\pmod{36}&a^{35}\pmod {p_{11}}&\\
14\pmod{48}&a^{14}\pmod {p_{12}}&\\
\hdashline
\multicolumn{3}{c}{M=2\prod_{i=1}^{12}p_i }
\end{array}\]
It can be concluded that there exists an arithmetic progression with  common difference $M$ (where $\omega(M) \leq 13$) such that its first term satisfies the congruence conditions in the middle column of the table, forcing the asymptotic density to be zero. This completes the proof of Theorem~\ref{p+-a^k}\ref{+-trivial}.
\end{proof}
\begin{proof}[Proof of Theorem \ref{p+-a^k}\ref{+-normal}]
When $\pi_a(2)\ge2$, let $p_1,p_2$ be two distinct primitive odd prime factors of $a^2-1$. Then $a\equiv-1\pmod{p_i}$ for $i=1,2$, and we can construct the following covering system.
\[\begin{array}{:r|r|r:}
\multicolumn{1}{c}{r_i\pmod{m_i}}&
\multicolumn{1}{c}{t_i\pmod{p_i}}&
\multicolumn{1}{c}{r_i'\pmod{m_i'}}\\
\hdashline
0\pmod2&1\equiv-a\pmod{p_1}&1\pmod2\\
1\pmod2&a\equiv-1\pmod{p_2}&0\pmod2\\
\hdashline
\multicolumn{3}{c}{M=2p_1p_2}
\end{array}\]
Choose an even integer $x$ satisfying the congruence conditions in the middle column of the table. Such an $x$ exists by the Chinese Remainder Theorem. By Proposition \ref{+-prime}, the intersection of $\{x+M\cdot h\}_{h=1}^{\infty}$ with $\left((U_a\cup V_a)\cup\overline{(U_a\cup V_a)}\right)$ has asymptotic density zero. Hence $\min\omega(M)\le3$.

The same argument as in the proof of Theorem \ref{p+-a^k}\ref{+-trivial} gives $\omega(M)\ge3$. Therefore $\min\omega(M)=3$. This completes the proof of Theorem \ref{p+-a^k}\ref{+-normal}.
\end{proof}
\begin{proof}[Proof of Theorem \ref{p+-a^k}\ref{+-complex}]
We shall prove that $\omega(M)$ can attain these values by constructing covering systems with the corresponding moduli.

When $m=0$, $a=2$, according to the conclusion in \cite{Sun2000}, Sun constructed a $(U_2\cup V_2)-$covering system with 18 moduli, which means $\min\omega(M)\le19$.
\[\begin{array}{:r|r|r:}
\multicolumn{1}{c}{r_i\pmod{m_i}}&\multicolumn{1}{c}{t_i\pmod{p_i}}&\multicolumn{1}{c}{r_i'\pmod{m_i'}}\\
\hdashline
&-1\pmod{5}&0\pmod4\\
&-2^6\pmod{17}&6\pmod8\\
&-2^{10}\pmod{13}&10\pmod{12}\\
&-2^{10}\pmod{257}&10\pmod{16}\\
&-2^{18}\pmod{241}&18\pmod{24}\\
&-2^2\pmod{97}&2\pmod{48}\\
0\pmod2&2^0\equiv-2\pmod{3}&1\pmod2\\
0\pmod3&2^0\pmod {7}&\\
2\pmod5&2^2\pmod {31}&\\
5\pmod9&2^5\pmod {73}&\\
3\pmod{10}&2^3\pmod {11}&\\
4\pmod{15}&2^4\pmod {151}&\\
11\pmod{18}&2^{11}\pmod {19}&\\
1\pmod{20}&2\pmod {41}&\\
25\pmod{30}&2^{25}\pmod {331}&\\
17\pmod{36}&2^{17}\pmod {109}&\\
35\pmod{36}&2^{35}\pmod {37}&\\
31\pmod{60}&2^{31}\pmod {61}&\\
\hdashline
\multicolumn{3}{c}{47867742232066880047611079\pmod{66483084961588510124010691590 }}
\end{array}\]
When $m=1$, $a=3$, we have $\min\omega(M)\le 74$, and here is an example for $\omega(M)=74$.

{\linespread{1}\[\tiny \begin{array}{:r|r|r:}
\multicolumn{1}{c}{r_i\pmod{m_i}}&\multicolumn{1}{c}{t_i\pmod{p_i}}&\multicolumn{1}{c}{r_i'\pmod{m_i'}}\\
\hdashline
&-3^{0}\pmod{13}&{0}\pmod{3}  \\
&-3^{7}\pmod{4561}&{7}\pmod{15}  \\
 &-3^{11}\pmod{73}&{11}\pmod{12} \\
 &-3^{19}\pmod{1181}&{19}\pmod{20} \\
&-3^{4}\pmod{530713}&{4}\pmod{36}  \\
 &-3^{31}\pmod{181}&{31}\pmod{45} \\
 &-3^{51}\pmod{1621}&{51}\pmod{45} \\
 &-3^{8}\pmod{927001} &{8}\pmod{45}\\
&-3^{10}\pmod{47763361} &{10}\pmod{60} \\
 &-3^{4}\pmod{757}&{4}\pmod{9} \\
3\pmod{4}&3^{3}\equiv-3^{1}\pmod{5}&1\pmod{4}\\
5\pmod{6}&3^{5}\equiv-3^{2}\pmod{7}&2\pmod{6}\\
9\pmod{10}&3^{9}\equiv-3^{4}\pmod{61}&4\pmod{10}\\
1\pmod{18}&3^{1}\equiv-3^{10}\pmod{19}&10\pmod{18}\\
7\pmod{18}&3^{7}\equiv-3^{16}\pmod{37}&16\pmod{18}\\
28\pmod{30}&3^{28}\equiv-3^{13}\pmod{31}&13\pmod{30}\\
10\pmod{30}&3^{10}\equiv-3^{25}\pmod{271}&25\pmod{30}\\
16\pmod{90}&3^{16}\equiv-3^{61}\pmod{387631}&61\pmod{90}\\
46\pmod{90}&3^{46}\equiv-3^{1}\pmod{755551}&1\pmod{90}     \\
2\pmod{5}&3^{2}\pmod{11}&\\
0\pmod{8}&3^{0}\pmod{41}&\\
2\pmod{16}&3^{2}\pmod{17}&\\
4\pmod{16}&3^{4}\pmod{193}&\\
6\pmod{24}&3^{6}\pmod{6481}&\\
1\pmod{25}&3^{1}\pmod{8951}&\\
6\pmod{25}&3^{6}\pmod{391151}&\\
14\pmod{40}&3^{14}\pmod{42521761}&\\
12\pmod{48}&3^{12}\pmod{97}&\\
26\pmod{48}&3^{26}\pmod{577}&\\
42\pmod{48}&3^{42}\pmod{769}&\\
3\pmod{50}&3^{3}\pmod{151}&\\
5\pmod{50}&3^{5}\pmod{22996651}&\\
14\pmod{72}&3^{14}\pmod{282429005041}&\\
0\pmod{75}&3^{0}\pmod{601}&\\
15\pmod{75}&3^{15}\pmod{9601}&\\
18\pmod{75}&3^{18}\pmod{2098303812601}&\\
44\pmod{80}&3^{44}\pmod{14401}&\\
28\pmod{80}&3^{28}\pmod{128653413121}&\\
13\pmod{100}&3^{13}\pmod{101}&\\
21\pmod{100}&3^{21}\pmod{394201}&\\
33\pmod{100}&3^{33}\pmod{61070817601}&\\
38\pmod{120}&3^{38}\pmod{241}&\\
110\pmod{120}&3^{110}\pmod{298801}&\\
20\pmod{120}&3^{20}\pmod{26050081}&\\
13\pmod{144}&3^{13}\pmod{1418632417}&\\
49\pmod{144}&3^{49}\pmod{56227703611393}&\\
166\pmod{180}&3^{166}\pmod{176401}&\\
21\pmod{180}&3^{21}\pmod{452808441334403281}&\\
45\pmod{200}&3^{45}\pmod{133201}&\\
73\pmod{200}&3^{73}\pmod{18055139801}&\\
85\pmod{200}&3^{85}\pmod{61459926512826500975801}&\\
36\pmod{225}&3^{36}\pmod{116101}&\\
141\pmod{225}&3^{141}\pmod{875701}&\\
186\pmod{225}&3^{186}\pmod{286870274711101}&\\
216\pmod{225}&3^{216}\pmod{515009259868501}&\\
11\pmod{225}&3^{11}\pmod{119634969443826601}&\\
154\pmod{240}&3^{154}\pmod{4801}&\\
236\pmod{240}&3^{236}\pmod{13921}&\\
105\pmod{240}&3^{105}\pmod{51383579021948491809121}&\\
273\pmod{300}&3^{273}\pmod{1201}&\\
146\pmod{300}&3^{146}\pmod{55201}&\\
266\pmod{300}&3^{266}\pmod{2229552891865882714320177992401}&\\
265\pmod{360}&3^{265}\pmod{116809201}&\\
76\pmod{360}&3^{76}\pmod{2081711451601}&\\
13\pmod{360}&3^{13}\pmod{26166382506293070985608961}&\\
145\pmod{400}&3^{145}\pmod{401}&\\
385\pmod{400}&3^{385}\pmod{\substack{5448241908438706389634325736427881279\\8757304500791752529639086947312737201}}&\\
211\pmod{450}&3^{211}\pmod{1801}&\\
386\pmod{450}&3^{386}\pmod{697381651}&\\
391\pmod{450}&3^{391}\pmod{1988005951}&\\
175\pmod{450}&3^{175}\pmod{16985251}&\\
193\pmod{450}&3^{193}\pmod{42371780936823290675409648751}&\\
565\pmod{600}&3^{565}\pmod{438156091706986101113661638401}&\\
\hdashline
\end{array}\begin{array}{l}
366501722088622036026338434559090127866761\\
853916107292797905033837212627490430024027\\
189348457433386527030833649656716792415590\\
743101324174240214657731421010736264533759\\
092705035475772836507313639657313293439653\\
591615026268074550490801764320199448556328\\
934838755150469857130042229131538696292073\\
251812626434188454217125656201025257506899\\
597799910331727580620327873478496267349642\\
077835284080825503546751023401032746440963\\
938444690920380923693573755507673134725597\\
245661955495116786361561490589561755694207\\
663353329821463446335172232318015158363664\\
464252461681169092323041124024604313912708\\
35586723431282\\
(\operatorname{mod} 1142453048040180061397022007369880910\\
061436151007720834093711684874842848558341\\
798469462073990417032226988923981866914370\\
375429624021848571373218531530811082472963\\
259406835982117453523799225333158068591811\\
923095539658405238512924373519870269669106\\
402935246072859865488061630407004424926668\\
291722737230820236585668380649569972638907\\
891413548430959058219585078001127274768773\\
380526215680746506589381600689603892209230\\
486536962386522371287885629170336526013898\\
423255857503852552581064503304770949791055\\
030997636126295216694639168606220758866345\\
564919179775710551491535418450794732446681\\
58963647885247417790)
\end{array}\]}
When $m=2$, $a=5$, we have $\min\omega(M)\le13 $, and here is an example for $\omega(M)=13$.
 \[\begin{array}{:r|r|r:}
    \multicolumn{1}{c}{r_i\pmod{m_i}}&\multicolumn{1}{c}{t_i\pmod{p_i}}&\multicolumn{1}{c}{r_i'\pmod{m_i'}}\\
    \hdashline
    &-5\pmod{13}&1\pmod4\\
    &-5^3\pmod {313}&3\pmod8\\
    &-5^7\pmod {17}&7\pmod{16}\\
    &-5^{15}\pmod {11489}&15\pmod{16}\\
    1\pmod{2}&5^{1}\equiv-5^0\pmod{3}&0\pmod{2}\\
    0\pmod{3}&5^0\pmod{31}&\\
     2\pmod{6}&5^2\pmod{7}&\\
    4\pmod{12}&5^4\pmod{601}&\\
     10\pmod{24}&5^{10}\pmod{390001}&\\
      22\pmod{48}&5^{22}\pmod{152587500001}&\\
    46\pmod{96}&5^{46}\pmod{97}&\\
     94\pmod{96}&5^{94}\pmod{240031591394168814433}&\\
    \hdashline
    \multicolumn{3}{c}{\begin{array}{c}
283605809013745064194636466982596141671439498524904912\\\pmod{861646471403756941676059059413243085145950318972269694}
    \end{array}}
    
    \end{array}\]
When $m=3$, $a=9$, we have $\min\omega(M)\le8 $, and here is an example for $\omega(M)=8$.
\[\begin{array}{:r|r|r:}
    \multicolumn{1}{c}{r_i\pmod{m_i}}&\multicolumn{1}{c}{t_i\pmod{p_i}}&\multicolumn{1}{c}{r_i'\pmod{m_i'}}\\
    \hdashline
    &-9\pmod{41}&1\pmod4\\
    &-9^3\pmod {193}&3\pmod8\\
    &-9^7\pmod {17}&7\pmod{8}\\
    1\pmod{2}&9^{1}\equiv-9^0\pmod{5}&0\pmod{2}\\
    0\pmod{3}&9^0\pmod{13}&\\
     2\pmod{3}&9^2\pmod{7}&\\
    4\pmod{6}&9^4\pmod{73}&\\
    \hdashline
    \multicolumn{3}{c}{7598691244\pmod{8936230030}}
    
    \end{array}\]
When $m=4$, $a=17$, we have $\min\omega(M)\le7 $, and here is an example for $\omega(M)=7$.
\[\begin{array}{:r|r|r:}
    \multicolumn{1}{c}{r_i\pmod{m_i}}&\multicolumn{1}{c}{t_i\pmod{p_i}}&\multicolumn{1}{c}{r_i'\pmod{m_i'}}\\
    \hdashline
    &-17\pmod{5}&1\pmod4\\
    &-17^3\pmod {29}&3\pmod4\\
    1\pmod{2}&17^{1}\equiv-17^0\pmod{3}&0\pmod{2}\\
    0\pmod{3}&17^0\pmod{307}&\\
     2\pmod{6}&17^2\pmod{7}&\\
    4\pmod{6}&17^4\pmod{13}&\\
    \hdashline
    \multicolumn{3}{c}{958148\pmod{24305190}}
    \end{array}\]

When $m=5$, $a=33$, we have $\min\omega(M)\le 7$, and here is an example for $\omega(M)=7$.
    \[\begin{array}{:r|r|r:}
    \multicolumn{1}{c}{r_i\pmod{m_i}}&\multicolumn{1}{c}{t_i\pmod{p_i}}&\multicolumn{1}{c}{r_i'\pmod{m_i'}}\\
    \hdashline
    &-33\pmod {5}&1\pmod4\\
    &-33^3\pmod {109}&3\pmod4\\
    1\pmod2&33\equiv-33^0\pmod{17}&0\pmod2\\
    0\pmod3&33^0\pmod {1123}&\\
    2 \pmod6 &33^2\pmod {7}&\\
    4\pmod6&33^4\pmod {151}&\\
    
    \hdashline
    \multicolumn{3}{c}{19707197962\pmod{21995313830}}
    
    \end{array}\]
    
When $m=9$, $a=513$, we have $\min\omega(M)\le 7$, and here is an example for $\omega(M)=7$.
    \[\begin{array}{:r|r|r:}
    \multicolumn{1}{c}{r_i\pmod{m_i}}&\multicolumn{1}{c}{t_i\pmod{p_i}}&\multicolumn{1}{c}{r_i'\pmod{m_i'}}\\
    \hdashline
    &-513^0\pmod{257}&0\pmod2\\
    &-513\pmod {5}&1\pmod4\\
    &-513^3\pmod {26317}&3\pmod4\\
    0\pmod3&513^0\pmod {7}&\\
    1 \pmod3 &513\pmod {139}&\\
    2\pmod3&513^2\pmod {271}&\\
    
    \hdashline
    \multicolumn{3}{c}{8422554709682\pmod{17834117963270}}
    
    \end{array}\]
    
When $m=17$, $a=131073$, we have $\min\omega(M)\le 7$, and here is an example for $\omega(M)=7$.
    \[\begin{array}{:r|r|r:}
    \multicolumn{1}{c}{r_i\pmod{m_i}}&\multicolumn{1}{c}{t_i\pmod{p_i}}&\multicolumn{1}{c}{r_i'\pmod{m_i'}}\\
    \hdashline
    &-131073^0\pmod{65537}&0\pmod2\\
    &-131073\pmod {5}&1\pmod4\\
    &-131073^3\pmod {397}&3\pmod4\\
    0\pmod3&131073^0\pmod {19}&\\
    1 \pmod3 &131073\pmod {31}&\\
    2\pmod3&131073^2\pmod {283}&\\
    
    \hdashline
    \multicolumn{3}{c}{4945043150602\pmod{43368938698430}}
    
    \end{array}\]
    
    For other $a=2^m+1$ such that $2^{m-1}+1$ is prime, we know $2^{m-1}+1$ must be a Fermat prime number. For such $a$, according to Lemma \ref{Zsigmondy}, we know for every $j\ge 2$, we have $\pi_a(j)\ge1$. The five classes in the right-hand column below form a distinct covering system with every modulus at most $12$. In Example~5.5 of \cite[p.~61]{Krukenberg1971}, Krukenberg constructed a distinct covering system with every modulus at least 13. The lcm of its moduli is $L=2^5\cdot 3^3\cdot5^2\cdot7\cdot11^2\cdot13\cdot17$. If $t$ denotes the number of its moduli, then $t\le\tau(L)-12=6\cdot4\cdot3\cdot2\cdot3\cdot2\cdot2-12=1716$, since every integer from $1$ to $12$ divides $L$. The moduli in the two covering systems are all distinct, so we may choose pairwise distinct odd primes $p_1,\ldots,p_{t+5}$ with the corresponding multiplicative orders. Thus there must exist an arithmetic progression $\{x+M\cdot h\}_{h=1}^{\infty}$ such that $\{x+M\cdot h\}_{h=1}^{\infty}\cap ({U_a\cup V_a})$ has zero asymptotic density, and $M=2\prod_{i=1}^{t+5}p_i$. So $\omega(M)=t+6\le1722$, with the following $(U_a\cup V_a)-$covering system.
    \[\begin{array}{:c|r|r:}
    \multicolumn{1}{c}{r_i\pmod{m_i}}&\multicolumn{1}{c}{t_i\pmod{p_i}}&\multicolumn{1}{c}{r_i'\pmod{m_i'}}\\
    \hdashline
    &-a^0\pmod {p_1}&0\pmod2\\
    &-a^0\pmod {p_2}&0 \pmod3 \\
    &-a\pmod {p_3}&1\pmod4\\
    &-a\pmod{p_4}&1\pmod6\\
    &-a^{11}\pmod{p_5}&11\pmod{12}\\
    \cdashline{1-1}
    \text{distinct covering system} &a^{\cdots} \pmod{p_6}&\\
    \text{with}&\multicolumn{1}{|c|}{\vdots}&\\
    \text{every modulus} \ge 13\text{\cite{Krukenberg1971}}&a^{\cdots} \pmod{p_{t+5}}&\\
    \hdashline
    \multicolumn{3}{c}{M={2\prod_{i=1}^{t+5}p_i }}
    \end{array}\]
This completes the proof of Theorem~\ref{p+-a^k}\ref{+-complex}.
\end{proof}

So we finish the proof of Theorem~\ref{p+-a^k}.
\section{Proof of Theorem \ref{p+a^k+a^l}}\label{proofp+a^k+a^l}
In this section we prove Theorem \ref{p+a^k+a^l}. According to Proposition \ref{+-prime-equivalence}, for all subsequent conclusions and proofs, there is no difference between $\Upsilon_a$ and $\left(\Upsilon_a\cup\overline{\Upsilon_a}\right)$ (the same applies to $\Psi_a$ and $\Omega_a$), and we only discuss the propositions on $\Upsilon_a$, $\Psi_a$ and $\Omega_a$. 
\begin{proof}[Proof of Theorem \ref{p+a^k+a^l}\ref{+trivial+}]
If $a-1$ has an odd prime factor $q$, consider the sequence $\{q+2+2qh\}_{h=1}^\infty$ and take modulo $q$. We find that $q+2+2qh=p+a^k+a^\ell$ holds only if $p=q$, which implies that $\{q+2+2qh\}_{h=1}^\infty\cap\Upsilon_a$ has asymptotic density zero. 

For a fixed odd $x$ and $M=2q$, where $q$ is an odd prime, the intersection $\{x+M\cdot h\}_{h=1}^\infty\cap\Upsilon_a$ has asymptotic density zero if and only if $q\mid a-1$ and $x\equiv2\pmod q$. Indeed, by Proposition~\ref{Upsilona-equivalance}, zero density implies $(x-a^k-a^\ell,2q)>1$ for all positive $k$ and $\ell$. Since $x-a^k-a^\ell$ is odd, $q\mid x-a^k-a^\ell$. Comparing this with $q\mid x-a^{k+1}-a^\ell$ and using $(a,q)=1$ gives $q\mid a-1$, and then $x\equiv2\pmod q$. Conversely, these conditions and oddness give $x\equiv q+2\pmod{2q}$, so the preceding construction applies. The case $M=2$ is excluded by Proposition~\ref{Upsilona-equivalance}, since $(x-2a,2)=1$.

By Propositions \ref{Psia-equivalance} and \ref{Omegaa-equivalance}, the same classification of common differences holds for $\Psi_a$ and $\Omega_a$, with the respective conditions $x\equiv-2\pmod q$ and $x\equiv0\pmod q$. The corresponding arithmetic progressions are $\{q-2+2qh\}_{h=1}^\infty$ and $\{q+2qh\}_{h=1}^\infty$, respectively. This completes the proof of Theorem~\ref{p+a^k+a^l}\ref{+trivial+}.
\end{proof}
Using the proof above, we can easily derive this conclusion. (The result can be verified directly by taking modulo $q$.)
\begin{corollary}\label{p+sa}
    If $a-1$ has an odd prime factor $q$, then for any positive integer $s$, there exists an arithmetic progression $\{x+M\cdot h\}_{h=1}^\infty$ in which only a subset of terms with asymptotic density $0$ can be represented as $p+a^{\ell_1}+a^{\ell_2}+\dots+a^{\ell_s}$, where every term has parity different from that of $s \cdot a$, such that 
    $$\{x+M\cdot h\}_{h=1}^\infty = 
    \begin{cases}
        \{2qh+s\}_{h=1}^\infty, &\text{if }2\nmid s\text{ and }2\mid a,\\
        \{2qh+s+q\}_{h=1}^\infty, &\text{otherwise.}
        \end{cases}$$
\end{corollary}
\begin{proof}[Proof of Theorem \ref{p+a^k+a^l}\ref{+normal+}]
We first show that $\omega(M)\ge 4$. 

For $\Upsilon_a$, if $\{x+M\cdot h\}_{h=1}^\infty\cap\Upsilon_a$ has asymptotic density zero, we know that $\omega(M)\ge3$ since $\pi_a(1)=0$. We then only need to prove that $\omega(M)\neq 3$. By Propositions \ref{Upsilona-equivalance} and \ref{Upsilona-covering}, there exists an $\Upsilon_a$-double covering system. Note that
$$\max_{t}\#\{(k,\ell)\in\mathbb{Z}_{e_a(q)}^2\mid a^k+a^\ell\equiv t\pmod{q}\}\le e_a(q),$$
so the maximum coverage of the double congruence class corresponding to $t\pmod q$ is at most $\frac{e_a(q)}{(e_a(q))^2}= \frac1{e_a(q)}$. Thus, if $\omega(M)=3$, then $M=2p_1p_2$ with $e_a(p_1)=e_a(p_2)=2$. Moreover, since $a^1+a^0=a^0+a^1$ always holds, the $\Upsilon_a$-double covering system must contain $\langle0,1\rangle,\langle1,0\rangle\pmod2$. Therefore, the remaining double congruence must be $\langle0,0\rangle,\langle1,1\rangle\pmod2$, which implies $a^0+a^0\equiv a^1+a^1\pmod{p_2}$. Since $p_2$ is odd, we have $p_2\nmid 2$, so $p_2\mid a-1$, which means $\pi_a(1)\ge1$. This is a contradiction.

We now present an example with $\omega(M)=4$ when $\pi_a(2)\ge3$. Let odd primes $p_1,p_2,p_3$ satisfy $e_a(p_1)=e_a(p_2)=e_a(p_3)=2$, and consider the following $\Upsilon_a$-double covering system:
\[\begin{array}{:r|r:}\multicolumn{1}{c}{\langle r_{i,1},r_{i,2}\rangle,\dots,\langle r_{i,2N_i-1},r_{i,2N_i}\rangle\pmod{m_i}}&\multicolumn{1}{c}{t_i\pmod{p_i}}\\
\hdashline
\langle0,1\rangle, \langle1,0\rangle\pmod{2}&a^0+a^1\pmod{p_1}\\
\langle1,1\rangle\pmod{2}&a^1+a^1\pmod{p_2}\\
\langle0,0\rangle\pmod{2}&a^0+a^0\pmod{p_3}\\
\hdashline
\multicolumn{2}{c}{M=2p_1p_2p_3}\end{array}\]
Thus, there exists a sequence $\{x+M\cdot h\}_{h=1}^\infty$ such that $\{x+M\cdot h\}_{h=1}^\infty\cap\Upsilon_a$ has asymptotic density zero with $M=2p_1p_2p_3$.

For $\Psi_a$, the proof is similar. We focus on $\Omega_a$ in the following content.

First, we know that $\omega(M)\ge3$. If $\omega(M)=3$, then $M=2p_1p_2$. Using the same method, we have $e_a(p_1)=e_a(p_2)=2$. Since $a^1-a^1=a^0-a^0$ always holds, the $\Omega_a$-double covering system must contain $\langle0,0\rangle,\langle1,1\rangle\pmod2$. Hence, the remaining double congruence must be $\langle0,1\rangle,\langle1,0\rangle\pmod2$, which implies $a^0-a^1\equiv a^1-a^0\pmod{p_2}$. Since $p_2$ is odd, we have $p_2\nmid 2$, so $p_2\mid a-1$, which means $\pi_a(1)\ge1$. This is a contradiction. 

We can also give an example with $\omega(M)=4$ when $\pi_a(2)\ge3$. Let odd primes $p_1,p_2,p_3$ satisfy $e_a(p_1)=e_a(p_2)=e_a(p_3)=2$, and consider the following $\Omega_a$-double covering system:
\[\begin{array}{:r|r:}\multicolumn{1}{c}{\langle r_{i,1},r_{i,2}\rangle,\dots,\langle r_{i,2N_i-1},r_{i,2N_i}\rangle\pmod{m_i}}&\multicolumn{1}{c}{t_i\pmod{p_i}}\\
\hdashline
\langle0,0\rangle, \langle1,1\rangle\pmod{2}&0\pmod{p_1}\\
\langle0,1\rangle\pmod{2}&a^0-a^1\pmod{p_2}\\
\langle1,0\rangle\pmod{2}&a^1-a^0\pmod{p_3}\\
\hdashline
\multicolumn{2}{c}{M=2p_1p_2p_3}\end{array}\]
Thus, there exists a sequence $\{x+M\cdot h\}_{h=1}^\infty$ such that $\{x+M\cdot h\}_{h=1}^\infty\cap\Omega_a$ has asymptotic density zero with $M=2p_1p_2p_3$. This completes the proof of Theorem~\ref{p+a^k+a^l}\ref{+normal+}.
    
\end{proof}

So we finish the proof of Theorem~\ref{p+a^k+a^l}.
\section{Proof of Theorem \ref{p+squarepowers}}\label{proofp+squarepowers}
In this section we prove Theorem~\ref{p+squarepowers}. 
According to Proposition \ref{+-prime}, if we have an $\Upsilon_a^\square$-double covering system, then we can obtain an arithmetic progression $\{x+M\cdot h\}_{h=1}^\infty$ such that $\{x+M\cdot h\}_{h=1}^\infty\cap\left(\Upsilon_a^\square\cup\overline{\Upsilon_a^\square}\right)$ has asymptotic density zero (the same applies to $\Psi_a^\square$ and $\Omega_a^\square$). For all subsequent conclusions and proofs, we only discuss the propositions on $\Upsilon_a^\square$, $\Psi_a^\square$ and $\Omega_a^\square$. 
\begin{proof}[Proof of Theorem \ref{p+squarepowers}\ref{sq++}]
    For $a\neq 3$, we consider the following covering system:
\[\begin{array}{:r|r:}\multicolumn{1}{c}{\langle r_{i,1},r_{i,2}\rangle,\dots,\langle r_{i,2N_i-1},r_{i,2N_i}\rangle\pmod{m_i}}&\multicolumn{1}{c}{t_i\pmod{p_i}}\\
\hdashline
\langle0,1\rangle, \langle1,0\rangle\pmod{4}&a^0+a^1\pmod{p_1}\\
\langle1,1\rangle\pmod{8}&a^1+a^1\pmod{p_2}\\
\langle0,0\rangle\pmod{2}&a^0+a^0\pmod{p_3}\\
\hdashline
\multicolumn{2}{c}{M=2p_1p_2p_3}\end{array}\]
Each $p_i$ above is a primitive odd prime divisor of $a^{m_i}-1$ for $i=1,2,3$. We note that the $\Upsilon_a^\square$-covering system covers $(0,1,4\pmod 8)\times (0,1,4 \pmod 8)$, so it covers $\mathbb S\times \mathbb S$. By Proposition \ref{+-prime}, there exists an arithmetic progression $\{x+M\cdot h\}_{h=1}^{\infty}$ such that $\{x+M\cdot h\}_{h=1}^{\infty}\cap \Upsilon_a^\square$ has asymptotic density zero. We also have that $\{-x+M\cdot h\}_{h=1}^{\infty}\cap \Psi_a^\square$ has asymptotic density zero.

For $a=3$, we consider the following covering system:
\[\begin{array}{:r|r:}\multicolumn{1}{c}{\langle r_{i,1},r_{i,2}\rangle,\dots,\langle r_{i,2N_i-1},r_{i,2N_i}\rangle\pmod{m_i}}&\multicolumn{1}{c}{t_i\pmod{p_i}}\\
\hdashline
\langle0,1\rangle, \langle1,0\rangle\pmod{3}&3^0+3^1\pmod{13}\\
\langle0,1\rangle, \langle1,0\rangle\pmod{4}&3^1+3^0\pmod{5}\\
\langle0,0\rangle\pmod{6}&3^0+3^0\pmod{7}\\
\langle1,1\rangle\pmod{8}&3^1+3^1\pmod{41}\\
\langle4,4\rangle\pmod{12}&3^4+3^4\pmod{73}\\
\hdashline
\multicolumn{2}{c}{1672519\pmod{2723630}}\end{array}\]

We note that the $\Upsilon_a^\square$-covering system covers $(0,1,4,9,12,16\pmod{24})\times (0,1,4,9,12,16\pmod{24})\supset\mathbb S\times \mathbb S$. By Proposition \ref{+-prime} and the Chinese Remainder Theorem, we have that $\{1672519+2723630h\}_{h=1}^{\infty}\cap \Upsilon_3^\square$ has asymptotic density zero. We also have that $\{-1672519+2723630h\}_{h=1}^{\infty}\cap \Psi_3^\square$ has asymptotic density zero.
This completes the proof of Theorem~\ref{p+squarepowers}\ref{sq++}.
\end{proof}
\begin{proof}[Proof of Theorem \ref{p+squarepowers}\ref{sq+-}]
For $a\neq 2,3$, we consider the following covering system:
\[\begin{array}{:r|r:}\multicolumn{1}{c}{\langle r_{i,1},r_{i,2}\rangle,\dots,\langle r_{i,2N_i-1},r_{i,2N_i}\rangle\pmod{m_i}}&\multicolumn{1}{c}{t_i\pmod{p_i}}\\
\hdashline
\langle0,1\rangle\pmod{2}&a^0-a^1\pmod{p_1}\\
\langle1,1\rangle\pmod{3}&a^1-a^1\pmod{p_2}\\
\langle0,0\rangle, \langle1,1\rangle\pmod{4}&a^0-a^0\pmod{p_3}\\
\langle1,0\rangle, \langle3,4\rangle\pmod{6}&a^1-a^0\pmod{p_4}\\
\langle9,0\rangle\pmod{12}&a^9-a^0\pmod{p_5}\\
\hdashline
\multicolumn{2}{c}{M=2p_1p_2p_3p_4p_5}\end{array}\]
We note that the $\Omega_a^\square$-covering system covers $(0,1,4,9\pmod{12})\times (0,1,4,9 \pmod{12})\supset\mathbb S\times \mathbb S$. By Proposition \ref{+-prime}, there exists an arithmetic progression $\{x+M\cdot h\}_{h=1}^{\infty}$ such that $\{x+M\cdot h\}_{h=1}^{\infty}\cap \Omega_a^\square$ has asymptotic density zero.

For $a=2$, we consider the following covering system:
\[\begin{array}{:r|r:}
\multicolumn{1}{c}{\langle r_{i,1},r_{i,2}\rangle,\dots,\langle r_{i,2N_i-1},r_{i,2N_i}\rangle\pmod{m_i}}&\multicolumn{1}{c}{t_i\pmod{p_i}}\\
\hdashline
\langle0,1\rangle\pmod{2}&2^0-2^1\pmod{3}\\
\langle0,0\rangle, \langle1,1\rangle\pmod{3}&0\pmod{7}\\
\langle0,0\rangle, \langle1,1\rangle\pmod{4}&0\pmod{5}\\
\langle1,4\rangle\pmod{8}&2^1-2^4\pmod{17}\\
\langle9,4\rangle\pmod{12}&2^9-2^4\pmod{13}\\
\langle1,0\rangle\pmod{24}&2^1-2^0\pmod{241}\\
\hdashline
\multicolumn{2}{c}{6623645\pmod{11184810}}\end{array}\]

We note that the $\Omega_a^\square$-covering system covers $(0,1,4,9,12,16\pmod{24})\times (0,1,4,9,12,16 \pmod{24})\supset\mathbb S\times \mathbb S$. By Proposition \ref{+-prime} and the Chinese Remainder Theorem, we have that $\{6623645+11184810h\}_{h=1}^{\infty}\cap \Omega_2^\square$ has asymptotic density zero.

For $a=3$, we consider the following covering system:
\[\begin{array}{:r|r:}\multicolumn{1}{c}{\langle r_{i,1},r_{i,2}\rangle,\dots,\langle r_{i,2N_i-1},r_{i,2N_i}\rangle\pmod{m_i}}&\multicolumn{1}{c}{t_i\pmod{p_i}}\\
\hdashline
\langle0,0\rangle, \langle1,1\rangle\pmod{3}&0\pmod{13}\\
\langle0,0\rangle, \langle1,1\rangle\pmod{4}&0\pmod{5}\\
\langle1,0\rangle\pmod{6}&3^1-3^0\pmod{7}\\
\langle4,1\rangle\pmod{8}&3^4-3^1\pmod{41}\\
\langle9,4\rangle\pmod{12}&3^9-3^4\pmod{73}\\
\langle0,9\rangle\pmod{16}&3^0-3^9\pmod{17}\\
\langle0,1\rangle\pmod{24}&3^0-3^1\pmod{6481}\\
\langle16,33\rangle\pmod{48}&3^{16}-3^{33}\pmod{97}\\
\hdashline
\multicolumn{2}{c}{13438009015405\pmod{29107894103470}}\end{array}\]

We note that the $\Omega_a^\square$-covering system covers $(0,1,4,9,16,25,33,36\pmod{48})\times (0,1,4,9,16,25,33,36\pmod{48})\supset\mathbb S\times \mathbb S$. By Proposition \ref{+-prime} and the Chinese Remainder Theorem, we have that $\{13438009015405+29107894103470h\}_{h=1}^{\infty}\cap \Omega_3^\square$ has asymptotic density zero.
This completes the proof of Theorem~\ref{p+squarepowers}\ref{sq+-}.
\end{proof}
So we finish the proof of Theorem~\ref{p+squarepowers}.
\section{Algorithms}\label{algorithms}
In this section we describe our algorithms in the proof of the main theorems. 
\subsection{Finding all minimally coverable multisets with $n$ entries}\label{alg-n}
\begin{definition}
    We define 
    $$\mathscr{M}(\{m_1,m_2,\dots,m_k\})=\max_{r_1,r_2,\dots,r_k}\frac{\#\left(\bigcup_{i=1}^k\{n\mid n\equiv r_i\pmod{m_i}\}\cap\{1,2,\dots,\operatorname{lcm}(m_1,\dots,m_k)\}\right)}{\operatorname{lcm}(m_1,\dots,m_k)}$$ 
    as the \textit{maximum coverage rate}. We assume that $\mathscr{M}(\varnothing)=0$. And the sets here refer to multisets.
\end{definition}

We can observe that the function $\mathscr{M}$ satisfies subadditivity. The following results are used to design the backtracking algorithms. 
\begin{proposition}
    If there exists a covering system $\{r_i\pmod{m_i}\}_{i=1}^n$, then for every $i\in\{1,\dots,n\}$ satisfying $\mathscr{M}(\{m_1,\dots,m_{i-1}\})<1$, we have
    $$\min_{i\le j\le n}m_j\le \left\lfloor\frac{n-i+1}{1-\mathscr{M}(\{m_1,\dots,m_{i-1}\})}\right\rfloor.$$
\end{proposition}
\begin{proof}
    Using the subadditivity of $\mathscr{M}$, we have
    $$1= \mathscr{M}(\{m_1,\dots,m_n\})\le \mathscr{M}(\{m_1,\dots,m_{i-1}\})+\sum_{t=i}^n\frac{1}{m_t}\le\mathscr{M}(\{m_1,\dots,m_{i-1}\})+\frac{n-i+1}{\min_{i\le j\le n}m_j},$$
    which yields the conclusion.
\end{proof}
\begin{corollary}
    If the multiset $\{m_1,\dots,m_n\}$ is coverable, $m_1\le\dots\le m_n$ and $\mathscr{M}(\{m_1,\dots,m_{i-1}\})<1$, we have
    $$m_i\le \left\lfloor\frac{n-i+1}{1-\mathscr{M}(\{m_1,\dots,m_{i-1}\})}\right\rfloor.$$
\end{corollary}
To find all minimally coverable multisets with $n$ entries, without loss of generality, we can suppose that $m_1\le\dots\le m_n$. Then if the first $i-1$ moduli are determined, we obtain an upper bound for the $i$-th modulus, and therefore the upper bound of the $i$-th modulus is determined. Thus, we can use a backtracking algorithm to find them.
\begin{algorithm}[H]
\caption{Backtracking Algorithm for Minimally Coverable Multisets}
\begin{algorithmic}
\Require $n$, minimally coverable multisets with $\le n-1$ entries
\State Initialize empty list $C\!overing$ and set $m_0=1$
\Function{backtrack}{$M\!oduli$}
    \State $i\gets\operatorname{len}(M\!oduli)+1$
    \State $L\gets\operatorname{lcm}(M\!oduli)$ \Comment{$\operatorname{lcm}(\varnothing)=1$}
    \If{$1+\sum_{p\mid L}v_p(L)(p-1)>n$}
        \State \Return
    \EndIf

    \If{$\operatorname{len}(M\!oduli)=n$}
        \If{$\exists\,p\mid L:\ \#\{j\in\{1,\dots,n\}:p\mid m_j\}<p$}
            \State \Return
        \EndIf
    \EndIf

    \If{\Call{$\mathscr{M}$}{$M\!oduli$}==1}
        \If{len($M\!oduli$)==$n$}
            \State add $M\!oduli$ to $C\!overing$
            \State \Return
        \Else
            \State \Return
        \EndIf
    \Else
        \If{len($M\!oduli$)==$n$}
            \State \Return
        \EndIf
    \EndIf

    \For{each $m_i$ in $\left\{m_{i-1},m_{i-1}+1,\dots,\left\lfloor\frac{n-i+1}{1-\mathscr{M}(\{m_1,\dots,m_{i-1}\})}\right\rfloor\right\}$}
        \State $M\!oduli$.append($m_i$) \Comment{Add $m_i$ to the end of $M\!oduli$}
        \State \Call{backtrack}{$M\!oduli$}
        \State $M\!oduli$.pop() \Comment{Remove the last element of $M\!oduli$}
    \EndFor
\EndFunction

\State \Call{backtrack}{$[\ ]$} \Comment{Here $[\ ]$ means an empty list}
\State Delete those lists in $C\!overing$ that contain a previously found minimally coverable proper submultiset.
\State \Return $C\!overing$

\end{algorithmic}
\end{algorithm}
\subsection{Finding minimally coverable multisets satisfying the $a$-covering condition}\label{alg-3}
On the basis of the above algorithm, we only need to add an additional judgment condition to find minimally coverable multisets satisfying the $a$-covering condition.
\begin{algorithm}[H]
\caption{Backtracking Algorithm with the $a$-Covering Condition}
\begin{algorithmic}
\Require $n$, minimally coverable multisets with $\le n-1$ entries satisfying the $a$-covering condition
\State Initialize empty list $C\!overing$ and set $m_0=1$
\Function{backtrack}{$M\!oduli$}
    \State $i\gets\operatorname{len}(M\!oduli)+1$
    \State $L\gets\operatorname{lcm}(M\!oduli)$ \Comment{$\operatorname{lcm}(\varnothing)=1$}
    \If{$1+\sum_{p\mid L}v_p(L)(p-1)>n$ or $\exists j\in\{1,\dots,i-1\}: \#\{j'\in\{1,\dots,i-1\}\mid m_{j'}=m_j\}> \pi_a(m_j)$}
        \State \Return
    \EndIf

    \If{$\operatorname{len}(M\!oduli)=n$}
        \If{$\exists\,p\mid L:\ \#\{j\in\{1,\dots,n\}:p\mid m_j\}<p$}
            \State \Return
        \EndIf
    \EndIf

    \If{\Call{$\mathscr{M}$}{$M\!oduli$}==1}
        \If{len($M\!oduli$)==$n$}
            \State add $M\!oduli$ to $C\!overing$
            \State \Return
        \Else
            \State \Return
        \EndIf
    \Else
        \If{len($M\!oduli$)==$n$}
            \State \Return
        \EndIf
    \EndIf

    \For{each $m_i$ in $\left\{m_{i-1},m_{i-1}+1,\dots,\left\lfloor\frac{n-i+1}{1-\mathscr{M}(\{m_1,\dots,m_{i-1}\})}\right\rfloor\right\}$}
        \State $M\!oduli$.append($m_i$) \Comment{Add $m_i$ to the end of $M\!oduli$}
        \State \Call{backtrack}{$M\!oduli$}
        \State $M\!oduli$.pop() \Comment{Remove the last element of $M\!oduli$}
    \EndFor
\EndFunction

\State \Call{backtrack}{$[\ ]$} \Comment{Here $[\ ]$ means an empty list}
\State Delete those lists in $C\!overing$ that contain a previously found minimally coverable proper submultiset.
\State \Return $C\!overing$

\end{algorithmic}
\end{algorithm}
The table in Appendix \ref{Process} reproduces the process of finding the $3$-covering system with 9 moduli. That table shows (from the perspective of moduli) that there exist only two $3$-covering systems with 9 moduli, $[3,4,6,8,9,12,18,18,24]$ and $[3,4,6,8,9,16,16,18,18]$. Using a GPU program, it takes only 5 minutes on an A100 (40GB) server.
\section{Final remarks}\label{final-remarks}
\subsection{About $\Upsilon_a\cup\Psi_a$, $\Psi_a\cup\Omega_a$, $\Omega_a\cup\Upsilon_a$ and $\Upsilon_a\cup\Psi_a\cup\Omega_a$}\label{p+-union}
According to Proposition \ref{+-prime-equivalence} and the discussion following it, for all subsequent conclusions and proofs, there is no difference between $(\Upsilon_a\cup\Psi_a)$ and $\left((\Upsilon_a\cup\Psi_a)\cup \overline{(\Upsilon_a\cup\Psi_a)}\right)$ (the same applies to $\Psi_a\cup\Omega_a$, $\Omega_a\cup\Upsilon_a$ and $\Upsilon_a\cup\Psi_a\cup\Omega_a$), and we only discuss the propositions on $\Upsilon_a\cup\Psi_a$, $\Psi_a\cup\Omega_a$, $\Omega_a\cup\Upsilon_a$ and $\Upsilon_a\cup\Psi_a\cup\Omega_a$. 

When $\pi_a(1)=0$ and $\pi_a(2)\ge3$, the $\Upsilon_a$-double covering
system in the proof of Theorem \ref{p+a^k+a^l}\ref{+normal+} also gives
a $(\Upsilon_a\cup\Psi_a\cup\Omega_a)$-double covering system, so the
lower bound in the same theorem implies $\min\omega(M)=4$ for all
four unions above.
\begin{proposition}
For every $a$ satisfying $\pi_a(1)\geq2$, assuming distinct odd primes $p_1,p_2\mid a-1$, there exists an arithmetic sequence of odd numbers $\{x+M\cdot h\}_{h=1}^{\infty}$ such that $\{x+M\cdot h\}_{h=1}^{\infty}\cap (\Upsilon_a\cup\Psi_a)$ has zero asymptotic density, with $M=2p_1p_2$. 
\end{proposition}
\begin{proof}
\[\begin{array}{:r|r:}\multicolumn{1}{c}{\langle r_{i,1},r_{i,2}\rangle\pmod{m_i}}&\multicolumn{1}{c}{t_i\pmod{p_i}}\\
\hdashline
\langle0,0\rangle\pmod{1}&a^0+a^0\pmod{p_1}\\
\langle0,0\rangle\pmod{1}&-a^0-a^0\pmod{p_2}\\
\hdashline
\multicolumn{2}{c}{M=2p_1p_2}\end{array}\]
Let $s_2 = p_2^{-1} \pmod{p_1}$ and $s_1 = p_1^{-1} \pmod{p_2}$. Noting that $a^0 = 1$, we can solve to obtain $x \equiv p_1p_2+2p_2 s_2 - 2p_1 s_1 \pmod{2p_1 p_2}$ satisfying the condition.
\end{proof} 
\begin{proposition}
For every $a$ satisfying $\pi_a(1)\geq2$, assuming distinct odd primes $p_1,p_2\mid a-1$, there exists an arithmetic sequence of odd numbers $\{x+M\cdot h\}_{h=1}^{\infty}$ such that $\{x+M\cdot h\}_{h=1}^{\infty}\cap (\Psi_a\cup\Omega_a)$ has zero asymptotic density, with $M=2p_1p_2$.
\end{proposition}
\begin{proof}
\[\begin{array}{:r|r:}\multicolumn{1}{c}{\langle r_{i,1},r_{i,2}\rangle\pmod{m_i}}&\multicolumn{1}{c}{t_i\pmod{p_i}}\\
\hdashline
\langle0,0\rangle\pmod{1}&-a^0-a^0\pmod{p_1}\\
\langle0,0\rangle\pmod{1}&a^0-a^0\pmod{p_2}\\
\hdashline
\multicolumn{2}{c}{M=2p_1p_2}\end{array}\]
Let $s_2\equiv p_2^{-1}\pmod{p_1}$. Noting that $a^0=1$, we find that $x\equiv p_1p_2-2p_2s_2\pmod{2p_1p_2}$ satisfies the condition.
\end{proof} 
\begin{proposition}
For every $a$ satisfying $\pi_a(1)\geq2$, assuming distinct odd primes $p_1,p_2\mid a-1$, there exists an arithmetic sequence of odd numbers $\{x+M\cdot h\}_{h=1}^{\infty}$ such that $\{x+M\cdot h\}_{h=1}^{\infty}\cap (\Omega_a\cup\Upsilon_a)$ has zero asymptotic density, with $M=2p_1p_2$.
\end{proposition}
\begin{proof}
\[\begin{array}{:r|r:}\multicolumn{1}{c}{\langle r_{i,1},r_{i,2}\rangle\pmod{m_i}}&\multicolumn{1}{c}{t_i\pmod{p_i}}\\
\hdashline
\langle0,0\rangle\pmod{1}&a^0-a^0\pmod{p_1}\\
\langle0,0\rangle\pmod{1}&a^0+a^0\pmod{p_2}\\
\hdashline
\multicolumn{2}{c}{M=2p_1p_2}\end{array}\]
Let $s_1= p_1^{-1}\pmod{p_2}$. Noting that $a^0=1$, we find that $x\equiv p_1p_2+2p_1s_1\pmod{2p_1p_2}$ satisfies the condition.
\end{proof} 
\begin{proposition}
For every $a$ satisfying $\pi_a(1)\geq3$, assuming distinct odd primes $p_1,p_2,p_3\mid a-1$, there exists an arithmetic sequence of odd numbers $\{x+M\cdot h\}_{h=1}^{\infty}$ such that $\{x+M\cdot h\}_{h=1}^{\infty}\cap (\Upsilon_a\cup\Psi_a\cup\Omega_a)$ has zero asymptotic density, with $M=2p_1p_2p_3$.
\end{proposition}
\begin{proof}
\[\begin{array}{:r|r:}\multicolumn{1}{c}{\langle r_{i,1},r_{i,2}\rangle\pmod{m_i}}&\multicolumn{1}{c}{t_i\pmod{p_i}}\\
\hdashline
\langle0,0\rangle\pmod{1}&a^0+a^0\pmod{p_1}\\
\langle0,0\rangle\pmod{1}&-a^0-a^0\pmod{p_2}\\
\langle0,0\rangle\pmod{1}&a^0-a^0\pmod{p_3}\\
\hdashline
\multicolumn{2}{c}{M=2p_1p_2p_3}\end{array}\]
Let $s_{2,3} =(p_2p_3)^{-1}\pmod{p_1}$, $s_{1,3}=(p_1p_3)^{-1}\pmod{p_2}$. Since $a^0=1$, we can get $x\equiv p_1p_2p_3+2p_2p_3s_{2,3}-2p_1p_3s_{1,3}\pmod{2p_1p_2p_3}$.
\end{proof} 
\subsection{Sum of powers of different base numbers}
In this subsection, we will mainly discuss the proposition of arithmetic progressions in which only a subset of terms with asymptotic density 0 can be represented as $\pm p+a_1^{\ell_1}+a_2^{\ell_2}$, where every term has parity different from that of $a_1+a_2$. Since in the following conclusions and proofs, there is no difference between $\pm p$ and $p$, we only need to consider the case of $p+a_1^{\ell_1}+a_2^{\ell_2}$.
\begin{definition}
    We assume the notation $\langle r_{i,1},r_{i,2},\dots,r_{i,k}\rangle\pmod{m_i}$ is short for $(r_{i,1}\pmod{m_i})\times(r_{i,2}\pmod{m_i})\times\dots\times(r_{i,k}\pmod{m_i})$, which is a congruence class in $\mathbb Z^k$. And the notation $\langle r_{i,1},r_{i,2},\dots,r_{i,k}\rangle\pmod{\langle m_{i,1},m_{i,2},\dots,m_{i,k}\rangle}$ is short for $(r_{i,1}\pmod{m_{i,1}})\times(r_{i,2}\pmod{m_{i,2}})\times\dots\times(r_{i,k}\pmod{m_{i,k}})$, which is a congruence class in $\mathbb Z^k$.
\end{definition}
When $k=2$, similar to double covering systems, we can consider the ``mixed double covering system''.
\begin{definition}
    The collection $\{\langle r_{i,1},r_{i,2}\rangle\pmod{\langle m_{i,1},m_{i,2}\rangle}\}_{i=1}^n$ is called a \textit{mixed double covering system} if $\bigcup_{i=1}^n\left(\langle r_{i,1},r_{i,2}\rangle\pmod{\langle m_{i,1},m_{i,2}\rangle}\right)=\mathbb Z\times\mathbb Z$. 
\end{definition}
\begin{definition}
    Suppose that there is a mixed double covering system 
    $$\{\langle r_{i,1},r_{i,2}\rangle, \langle r_{i,3},r_{i,4}\rangle,\dots,\langle r_{i,2N_i-1},r_{i,2N_i}\rangle\pmod{\langle m_{i,1},m_{i,2}\rangle}\}_{i=1}^n$$
    and a set of distinct odd primes $\{p_i\}_{i=1}^n$ with $p_i\nmid a_1a_2$ such that $e_{a_1}(p_i)=m_{i,1},e_{a_2}(p_i)=m_{i,2}$. If there exists $\{t_i\}_{i=1}^n$ such that 
    $$ a_1^{r_{i,1}}+a_2^{r_{i,2}}\equiv a_1^{r_{i,3}}+a_2^{r_{i,4}}\equiv\dots\equiv a_1^{r_{i,2N_i-1}}+a_2^{r_{i,2N_i}}\equiv t_i\pmod{p_i} ,$$
    then we call the mixed double covering system an \textit{$(a_1,a_2)-$mixed double covering system}. And we call a set of primes (which may not be unique) $\{p_i\}_{i=1}^n$ the \textit{prime set corresponding to that $(a_1,a_2)-$mixed double covering system}. 
\end{definition}
Here is an obvious observation.
\begin{proposition}
    If there exists an odd prime $p$ such that $p\mid (a_1-1,a_2-1)$, then there is an arithmetic progression $ \{x+M\cdot h\}_{h=1}^\infty$ satisfying the conditions above: $\begin{cases}
        \{2p\cdot h+2\}_{h=1}^\infty&\text{if }2\nmid a_1+a_2\\\{2p\cdot h+p+2\}_{h=1}^\infty&\text{if }2\mid a_1+a_2
    \end{cases}$.
\end{proposition}
For the case where there does not exist any odd prime $p$ such that $p\mid (a_1-1,a_2-1)$, the problem is very complicated. We only give one case here that is barely solvable.
\begin{proposition}
    If there are four distinct odd primes $p_1,p_2,p_3,p_4$ such that $p_i\mid (a_1+1,a_2+1)$ for each $i$, then there exists an arithmetic progression satisfying the conditions above with common difference $2p_1p_2p_3p_4$.
\end{proposition}
\begin{proof}
    We have this $(a_1,a_2)-$covering system
\[\begin{array}{:r|r:}
\multicolumn{1}{c}{\langle r_{i,1},r_{i,2}\rangle\pmod{\langle m_{i,1},m_{i,2}\rangle}}&\multicolumn{1}{c}{t_i\pmod{p_i}}\\
\hdashline
\langle0,0\rangle\pmod{\langle2,2\rangle}&a_1^0+a_2^0\pmod{p_1}\\
\langle1,0\rangle\pmod{\langle2,2\rangle}&a_1^1+a_2^0\pmod{p_2}\\
\langle0,1\rangle\pmod{\langle2,2\rangle}&a_1^0+a_2^1\pmod{p_3}\\
\langle1,1\rangle\pmod{\langle2,2\rangle}&a_1^1+a_2^1\pmod{p_4}\\
\hdashline
\multicolumn{2}{c}{M=2p_1p_2p_3p_4}
\end{array}\]
To ensure that terms in $\{x+Mh\}_{h=1}^\infty$ have parity different from that of $a_1+a_2$, we need to add the condition $x\equiv a_1+a_2+1\pmod2$. Let $p_0=2$ and $s_i=\left(\frac{M}{p_i}\right)^{-1}\pmod{p_i}$ for $i=0,1,2,3,4$. By the Chinese Remainder Theorem, noting that $s_0=1$, we have 
$$x\equiv\frac{(a_1+a_2+1)M}{2}+\frac{2Ms_1}{p_1}+\frac{(1+a_1)Ms_2}{p_2}+\frac{(1+a_2)Ms_3}{p_3}+\frac{(a_1+a_2)Ms_4}{p_4}\pmod{M}$$
satisfying the condition.
\end{proof}
In particular, we have the following corollary as an example.
\begin{corollary}
    In the arithmetic progression $\{6270h+4235\}_{h=1}^\infty$, the asymptotic density of terms that can be represented as $p+6269^{\ell_1}+12539^{\ell_2}$ is zero.
\end{corollary}
\subsection{Existence of $k-$tuple covering system}
We can also define $(a_1,a_2,\dots,a_k)$-mixed $k$-tuple covering systems.
\begin{definition}
    The collection $\{\langle r_{i,1},r_{i,2},\dots,r_{i,k}\rangle\pmod{\langle m_{i,1},m_{i,2},\dots,m_{i,k}\rangle}\}_{i=1}^n$ is called a \textit{mixed $k$-tuple covering system} if $\bigcup_{i=1}^n\left(\langle r_{i,1},r_{i,2},\dots,r_{i,k}\rangle\pmod{\langle m_{i,1},m_{i,2},\dots,m_{i,k}\rangle}\right)=\mathbb Z^k$. 
\end{definition}
\begin{definition}
    Suppose that there is a mixed $k$-tuple covering system
    $$\{\langle r_{i,1},r_{i,2},\dots,r_{i,k}\rangle, \langle r_{i,k+1},r_{i,k+2},\dots,r_{i,2k}\rangle,\dots,\langle r_{i,kN_i-k+1},\dots,r_{i,kN_i}\rangle\pmod{\langle m_{i,1},m_{i,2},\dots,m_{i,k}\rangle}\}_{i=1}^n$$
    and a set of distinct odd primes $\{p_i\}_{i=1}^n$ with $p_i\nmid a_1\cdots a_k$ such that $e_{a_j}(p_i)=m_{i,j}$ for $j=1,\dots,k$. If there exists $\{t_i\}_{i=1}^n$ such that 
    $$ \sum_{j=1}^k a_j^{r_{i,j}}\equiv \sum_{j=1}^k a_j^{r_{i,k+j}}\equiv\dots\equiv \sum_{j=1}^k a_j^{r_{i,(N_i-1)k+j}}\equiv t_i\pmod{p_i} ,$$
    then we call the mixed $k$-tuple covering system an \textit{$(a_1,a_2,\dots,a_k)$-mixed $k$-tuple covering system}. And we call a set of primes (which may not be unique) $\{p_i\}_{i=1}^n$ the \textit{prime set corresponding to that $(a_1,a_2,\dots,a_k)$-mixed $k$-tuple covering system}. 
\end{definition}
Just as we cannot deny the existence of (single) covering systems solely from the sum of densities (because $\sum_{j=1}^\infty\frac1j=\infty$), the following conclusion demonstrates that we also cannot deny the existence of $(a_1,a_2,\dots,a_k)$-mixed $k$-tuple covering systems merely based on the sum of densities. In the sums and counting formulas below, primes $p$ are restricted by $p\nmid a_1\cdots a_k$, and each counted tuple satisfies $0\le\ell_i<e_{a_i}(p)$ for $i=1,\dots,k$.
\begin{proposition}
We have
\[
\sum_{p\ \text{odd prime}} \frac{\max\limits_{t} \ \# \Bigl\{ (\ell_1,\dots,\ell_k) \ \Big| \ a_1^{\ell_1} + \dots + a_k^{\ell_k} \equiv t \pmod{p} \Bigr\}}{\prod_{i=1}^{k} e_{a_i}(p)} = \infty.
\]
\end{proposition}
\begin{proof}
Consider the random variable \(
Y = a_1^{\ell_1} + \dots + a_k^{\ell_k} \pmod{p}
\), where each exponent \(\ell_i\) is chosen independently and uniformly from the set \(\{0,1,\dots,e_{a_i}(p)-1\}\).  
The total number of possible tuples \((\ell_1,\dots,\ell_k)\) is
\(N = \prod_{i=1}^{k} e_{a_i}(p)\).
For each fixed tuple, the sum \(a_1^{\ell_1}+\dots+a_k^{\ell_k}\) taken modulo \(p\) yields a value in \(\{0,1,\dots,p-1\}\).

Let
\[
K = \max_{t} \ \# \bigl\{ (\ell_1,\dots,\ell_k) \big| a_1^{\ell_1} + \dots + a_k^{\ell_k} \equiv t \pmod{p} \bigr\}.
\]
Then the probability that \(Y\) equals a given residue \(t\) is
\[
P(Y = t) = \frac{\#\{(\ell_1,\dots,\ell_k)\big| a_1^{\ell_1}+\dots+a_k^{\ell_k} \equiv t \pmod{p}\}}{N} \le \frac{K}{N}.
\]
On the other hand, since \(Y\) can take only \(p\) distinct values, by the pigeonhole principle (or the fact that the sum of probabilities over all \(t\) is 1), there must exist some residue \(t_0\) such that \(P(Y = t_0) \ge \frac{1}{p}\).
Indeed, if \(P(Y = t) < \frac1p\) for every \(t\), then summing over all \(p\) residues would give a total probability less than 1, a contradiction. Consequently,
\(\frac{K}{N} \ge P(Y = t_0) \ge \frac{1}{p}\).

Thus \(\frac{K}{\prod_{i=1}^{k} e_{a_i}(p)} \ge \frac{1}{p}\).

Now summing over all odd primes gives
\[
\sum_{p\ \text{odd prime}} \frac{\max_{t} \ \# \bigl\{ (\ell_1,\dots,\ell_k) \big| a_1^{\ell_1} + \dots + a_k^{\ell_k} \equiv t \pmod{p} \bigr\}}{\prod_{i=1}^{k} e_{a_i}(p)} \ge \sum_{p\ \text{odd prime}} \frac{1}{p}=\infty.
\]
\end{proof}
Since the maximal coverage rate of the multiple residue class 
\[
\begin{gathered}
\langle r_{j,1},r_{j,2},\dots,r_{j,k}\rangle,\ \langle r_{j,k+1},r_{j,k+2},\dots,r_{j,2k}\rangle,\dots,\langle r_{j,kN_j-k+1},\dots,r_{j,kN_j}\rangle\\
\pmod{\langle e_{a_1}(p_j),e_{a_2}(p_j),\dots,e_{a_k}(p_j)\rangle}
\end{gathered}
\] 
corresponding to \(p_j\) is \( \frac{\max_{t_j} \ \# \{ (\ell_1,\dots,\ell_k) \mid a_1^{\ell_1} + \dots + a_k^{\ell_k} \equiv t_j \pmod{p_j} \}}{\prod_{i=1}^{k} e_{a_i}(p_j)}\), whose sum is divergent, we cannot deny the existence of $(a_1,a_2,\dots,a_k)$-mixed $k$-tuple covering systems merely based on the sum of densities.

Regarding (classical) distinct covering systems, there are two typical restrictions. First, in 2015, Hough \cite{Hough2015} proved that the least modulus in such a system is bounded, specifically by \(10^{16}\). And later the bound is improved to $ 616000$ by Balister et al. \cite{BBMST2022}. Second, Hough and Nielsen \cite{HN2019} proved that the set of moduli cannot all be coprime to 6; that is, at least one modulus must be even, or at least one must be a multiple of 3, and their result is further refined by Balister et al. \cite{BBMST2022}.  For $(a_1,a_2,\dots,a_k)$-mixed $k$-tuple covering systems, if the \(a_i\) are not exactly the same, we expect that they have similar properties, behaving quite differently from the case where $a_1=a_2=\dots=a_k$. These properties will also be reflected in the arithmetic progression. The equivalent formulations below follow from Proposition~\ref{Ua-equivalance}. Indeed, let $M$ be positive, even and square-free, with $(M,a_1\cdots a_k)\mid2$, and let $y\equiv a_1+\cdots+a_k+1\pmod2$. If
\[
\left(y-\sum_{j=1}^k a_j^{\ell_j},M\right)=1
\]
for some positive exponent tuple, fix $\ell_2,\ldots,\ell_k$ and put $c=\sum_{j=2}^k a_j^{\ell_j}$. Proposition~\ref{Ua-equivalance}, applied to the base $a_1$ and residue $y-c$, gives positive lower asymptotic density after translation by $c$. Thus a zero-density intersection with $\{p+a_1^{\ell_1}+\cdots+a_k^{\ell_k}\}$ forces this gcd to exceed $1$ for every positive exponent tuple. Each difference is odd, so the nonempty collections of solutions to
\[
\sum_{j=1}^k a_j^{r_j}\equiv y\pmod p,
\qquad 0\le r_j<e_{a_j}(p),
\]
for odd primes $p\mid M$ cover all positive exponent tuples and, by periodicity, all of $\mathbb Z^k$. They form an $(a_1,\ldots,a_k)$-mixed $k$-tuple covering system. Conversely, such a system with corresponding primes $p_i$ gives, by the Chinese Remainder Theorem, a progression of modulus $2\prod_i p_i$ with the required parity. Any representation of a term as $p+a_1^{\ell_1}+\cdots+a_k^{\ell_k}$ forces $p$ to be one of the $p_i$, giving only $O((\log X)^k)$ positive terms up to $X$, and hence zero asymptotic density.
\section*{Acknowledgement}
Huixi Li's research is supported by the National Natural Science Foundation of China (Grant No.12561001). 

\appendix

\section{Process of finding covering system}\label{Process}
{\linespread{0.85}\setlength{\tabcolsep}{3pt}
\begin{table}[H]
\centering
{\scriptsize 
\begin{tabular}{cccccccccc|c|c|c|c|c|c|c|c|c|cccccccccc}
\cline{1-9} \cline{11-19} \cline{21-29}
\multicolumn{1}{|c|}{10}                   & \multicolumn{1}{c|}{}                     & \multicolumn{1}{c|}{}                    & \multicolumn{1}{c|}{}                     & \multicolumn{1}{c|}{}   & \multicolumn{1}{c|}{}   & \multicolumn{1}{c|}{} & \multicolumn{1}{c|}{} & \multicolumn{1}{c|}{} &  &                      &                      & 12                   &                      &                       &                      &                      &                      &    & \multicolumn{1}{c|}{} & \multicolumn{1}{c|}{}                     & \multicolumn{1}{c|}{}                     & \multicolumn{1}{c|}{}                     & \multicolumn{1}{c|}{}                     & \multicolumn{1}{c|}{20}                   & \multicolumn{1}{c|}{}                     & \multicolumn{1}{c|}{}                     & \multicolumn{1}{c|}{}                     & \multicolumn{1}{c|}{}                                                  \\
\end{tabular}}
\end{table}}
\bibliographystyle{plain}
\bibliography{bib}
\end{document}